\documentclass[11pt,a4paper]{article}
\usepackage[utf8]{inputenc}
\usepackage[T1]{fontenc}
\usepackage{lmodern}
\input{glyphtounicode}\pdfgentounicode=1
\usepackage[margin=2.5cm]{geometry}

\usepackage{amsmath,amssymb,amsthm,mathtools,bm}
\usepackage{booktabs,graphicx,xcolor,array,tabularx}
\usepackage{enumitem}
\usepackage{tikz}
\usetikzlibrary{arrows.meta}
\usepackage{algorithm,algpseudocode}
\usepackage{etoolbox}
\usepackage[hidelinks]{hyperref}
\usepackage[capitalise,noabbrev]{cleveref}
\usepackage[
    style=numeric-comp,
    sorting=nyt,
    backend=biber,
    defernumbers,
    doi=true,
    isbn=false,
    url=false,
    eprint=false,
    giveninits=true,
    maxnames=6, 
    block=none]{biblatex}
\allowdisplaybreaks[1]
\newcommand{\R}{\mathbb{R}}
\newcommand{\N}{\mathbb{N}}

\newcommand{\eps}{\varepsilon}
\newcommand{\dx}{\triangle x}
\newcommand{\dt}{\triangle t}
\newcommand{\Mb}{\overline{M}}
\newcommand{\Om}{\Omega}
\DeclareMathOperator{\diag}{diag}
\DeclareMathOperator{\spn}{span}
\DeclareMathOperator{\ran}{ran}
\newcommand{\eq}{\mathrm{eq}}
\newcommand{\dd}{\mathrm{d}}
\newcolumntype{L}{>{\raggedright\arraybackslash}X}

\newtheorem{theorem}{Theorem}[section]
\newtheorem{lemma}[theorem]{Lemma}
\newtheorem{corollary}[theorem]{Corollary}
\newtheorem{proposition}[theorem]{Proposition}
\theoremstyle{definition}

\newtheorem{remark}[theorem]{Remark}

\title{Top-down construction of lattice Boltzmann schemes for\\ partial differential equations of second order:\\ derivation, analysis and comparison of wave-equation schemes}

\author{Stephan Simonis$^{1,2,3,}$\thanks{Corresponding author, \texttt{stephan.simonis@kit.edu}}, Mathias J. Krause$^{1,2}$, \\[1.2ex]
{\footnotesize\begin{minipage}{0.95\linewidth}\centering
$^{1}$Lattice Boltzmann Research Group,\\ Karlsruhe Institute of Technology, 76131 Karlsruhe, Germany\\[0.6ex]
$^{2}$Institute for Applied and Numerical Mathematics,\\ Karlsruhe Institute of Technology, 76131 Karlsruhe, Germany\\[0.6ex]
$^{3}$Seminar for Applied Mathematics,\\ ETH Zurich, 8092 Zurich, Switzerland
\end{minipage}}}
\date{}

\begin{document}
\maketitle

\begin{abstract}
Lattice Boltzmann schemes for equations outside fluid dynamics are usually found by proposing a kinetic model and checking which equation it approximates. We take the opposite direction and ask what a target equation of second order fixes in such a scheme, and what remains to be imposed or chosen. The tool is the expansion of the lattice Boltzmann equation in half-step form, written as a dimension-independent recursion in raw moments with the equilibrium coefficients and the relaxation rates as unknowns. We carry the construction out for the wave equation. For relaxation rates in $(0,2)$ we prove that the slow dynamics of such a scheme is of first order in time for its conserved moments, so that a Cauchy problem with two initial data needs two conserved moments. The recursion fixes the solution $u$ and its flux as conserved moments, the acoustic scaling, the second equilibrium moments and the non-dissipative relaxation rate $\omega = 2$. Completed by an equilibrium that is an orthogonal projection in a weighted inner product, the result is the known family of linear acoustic schemes on $D_1Q_3$, $D_2Q_5$, $D_2Q_9$, $D_3Q_{19}$ and $D_3Q_{27}$; what we add is their analysis. We prove stability in a weighted norm, conserved at $\omega = 2$, and the bounds $3/5$, $9/19$ and $1/2$ on the squared Courant number $\theta = c^{2}\dt^{2}/\dx^{2}$ for weights with an isotropic leading error. At $\omega = 2$ these bounds are sharp, by proof on $D_1Q_3$ and $D_2Q_5$ and by numerical evidence on the other lattices. An exact reduction along a lattice axis shows that no scheme of the family with positive weights exceeds second order in two and three dimensions. A symbolic implementation performs the construction and emits the schemes for the open-source library OpenLB. Computations on graphics processing units confirm the second order of convergence and the stability limits.
\end{abstract}


\section{Introduction}\label{sec:intro}

Lattice Boltzmann methods advance a small set of populations on a regular lattice by a local collision followed by a shift to the neighboring nodes. The locality of the collision makes them efficient on parallel hardware, and they are by now used well beyond fluid flow, for advection--diffusion, shallow-water, wave and elasticity problems \cite{kruger2017lattice}. For an equation outside fluid dynamics a scheme is usually found by trial. One proposes a kinetic model and checks afterwards, by a Chapman--Enskog or asymptotic expansion, which equation it approximates \cite{kruger2017lattice,junk2005asymptotic}. This route does not tell which conserved moments, which scaling of the time step and which equilibrium the target equation requires, nor which properties of a working scheme are consequences of the equation and which are decisions of its designer.

The opposite direction, from the equation to the scheme, has been taken in several ways. In \cite{simonis2020relaxation,simonis2023constructing} a relaxation system is constructed for a scalar advection--diffusion equation, its diagonalization gives a discrete-velocity model, and the lattice Boltzmann scheme is the limit-consistent discretization of this model \cite{simonis2023pde,simonis2025limit}. Otomo, Boghosian and Dubois design equilibria from the target equation by Taylor expansion \cite{otomo2017two}. Kummerl\"ander, Bukreev and Krause derive vectorial schemes, with one set of populations per unknown, for systems of conservation laws symbolically and emit kernels for the library OpenLB \cite{kummerlaender2026automated}. For the analysis of a given scheme three tools are available: the equivalent equations of Dubois \cite{dubois2008equivalent,dubois2022nonlinear}, the recursive asymptotic expansion of the lattice Boltzmann equation in half-step form of Geier and coworkers \cite{geier2018fourth,boolakee2023new}, and the reformulation as a finite-difference scheme for the conserved moments by Bellotti, Graille and Massot \cite{bellotti2022finite}. Each of the constructions starts from a kinetic ansatz of a particular form, and the analysis tools are applied to schemes that are given. To our knowledge, the question which ingredients of a scheme the target equation determines, and which have to be imposed or chosen in addition, has not been separated from the construction. It arises in particular for equations of second order in time, which need two initial data.

In this paper we use the half-step expansion as a construction tool. We read it as a recursion in raw moments in which the equilibrium coefficients and the relaxation rates are unknowns, and we compare the coefficients of the resulting modified equations with the target equation order by order. The setting is that of linear equations of second order on periodic boxes, and the case we work out in full is the wave equation $\partial_{tt}u - c^{2}\bm{\Delta} u = 0$. The wave equation is the simplest equation of second order in time, so it is the first case in which the number of conserved moments is a question. It is also a case in which the answer can be checked, because lattice Boltzmann schemes for it exist. Indeed, the linear schemes that the construction leads to are known: they are the linear acoustic lattice Boltzmann schemes, their $D_2Q_5$ member is the wave model of Chopard and coworkers \cite{chopard1997wave,chopard1998wave}, and a form with general weights was written down by Velasco, Mu\~noz and Mendoza \cite{velasco2019lattice}. Deriving them again is nevertheless informative. It separates what the equation fixes from what is imposed and what is chosen, and the tools of the derivation yield statements about these schemes that we did not find in the literature. \Cref{sec:comparison} gives the relation to prior work in detail; the contributions are the following.

First, we formulate the recursion as a symbolic procedure that is independent of the dimension (\cref{alg:recursion}), and we prove in which sense a Cauchy problem with two data needs two conserved moments (\cref{prop:orderintime}). For the wave equation the recursion fixes the conserved moments, the scaling, the second equilibrium moments and the relaxation rate $\omega = 2$; \cref{fig:overview} records which further properties of the schemes are imposed and which are chosen.
Second, we prove that the schemes are stable in a weighted norm of the populations for every relaxation rate in $(0,2]$ and that this norm is conserved at $\omega = 2$ (\cref{thm:stability,cor:stabd}). The positivity of the rest weight bounds the squared Courant number $\theta = c^{2}\dt^{2}/\dx^{2}$ by $3/5$ on $D_2Q_9$, by $9/19$ on $D_3Q_{27}$ and by $1/2$ on $D_3Q_{19}$ and $D_2Q_5$. At $\omega = 2$ these bounds are sharp, which we prove on $D_1Q_3$ and $D_2Q_5$ and observe numerically on the other lattices.
Third, we show that at $\omega = 2$ the scheme on $D_1Q_3$ and on $D_2Q_5$ is the leap-frog scheme for $u$ for arbitrary initial populations, and that on the lattices with diagonal velocities it shares the modified equation of the leap-frog scheme to second order but has a stricter time-step limit (\cref{prop:leapfrog}).
Fourth, an exact reduction along a lattice axis to the $D_1Q_3$ scheme (\cref{prop:axis}) shows that every scheme of the family with $\theta<1$ is of order at most two; this includes all members with positive weights in two and three dimensions (\cref{cor:orderlimit}).
Fifth, for the nonlinear equation $\partial_{tt}u = \bm{\Delta} F(u)$ we show that the linearization of a shallow-water-type equilibrium is again a member of the stable family, so that $\omega = 2$ remains admissible under a linearized Courant condition (\cref{prop:quasilinear_stability}).
Finally, a generator performs the recursion symbolically and emits the schemes for OpenLB, and computations on graphics processing units (GPUs) test the statements above.

The paper is organized as follows. \Cref{sec:construction} introduces the kinetic scheme and the recursion, proves \cref{prop:orderintime} and recalls the weighted inner product in which the equilibria are projections. \Cref{sec:derivation} derives the wave schemes in one and several dimensions and for a nonlinear flux, and summarizes which of their properties are derived, imposed or chosen. \Cref{sec:analysis} contains the analysis: dispersion relation, stability, the relation to the leap-frog scheme, the axis reduction with the order limit, the anisotropy of the phase error, and the linearized stability of the nonlinear scheme. \Cref{sec:comparison} relates the schemes and the results to the literature. \Cref{sec:pipeline} describes the generator and the emission of code for OpenLB, and \cref{sec:verification} documents the numerical experiments. \Cref{sec:conclusion} concludes and names open problems.

\section{Setting and the top-down construction}\label{sec:construction}

This section fixes the class of schemes and the tool of the construction. We introduce the target equations and the lattice Boltzmann equation with a relaxation of raw moments (\cref{sec:setting}), derive the recursion that expresses the modified equations of such a scheme through its equilibrium moments (\cref{sec:recursion}), and explain how the comparison with a target equation is carried out and which structure it starts from (\cref{sec:structure}). \Cref{sec:stabframework} recalls the weighted inner product on which all stability statements of the paper rest, and \cref{sec:status} declares the status of the steps that were done by computer.

\subsection{Target equations and kinetic scheme}\label{sec:setting}
Let $U\subset\R^{d}$ be a box with periodic boundary conditions. Throughout, vectors are printed in bold italic ($\bm{x}$, $\bm{j}$) with plain indexed components ($x_\alpha$, $j_\alpha$), matrices and tensors in bold upright ($\mathbf{G}$, $\mathbf{P}$), step sizes and differences with $\triangle$ ($\triangle x$, $\triangle t$), and the gradient and the Laplacian as the bold operators $\bm{\nabla}$ and $\bm{\Delta}$. We consider linear equations of second order with constant coefficients for $u\colon U\times(0,T]\to\R$,
\begin{align}\label{eq:generalPDE}
  \alpha_2\,\partial_{tt}u + \alpha_1\,\partial_{t}u - \sum_{\gamma,\delta=1}^{d} A_{\gamma\delta}\,\partial_{\gamma}\partial_{\delta}u + \sum_{\gamma=1}^{d} b_{\gamma}\,\partial_{\gamma}u = 0 ,
\end{align}
with $\mathbf{A}$ symmetric positive definite. The equation is elliptic for $\alpha_2=\alpha_1=0$, parabolic for $\alpha_2 = 0\ne\alpha_1$, which is the advection--diffusion equation $\partial_t u + \bm{b}\cdot\bm{\nabla} u = D\bm{\Delta} u$, and hyperbolic for $\alpha_2>0$. The parabolic case serves as a check of the procedure in \cref{sec:structure}. The case that we treat in full is the wave equation
\begin{align}\label{eq:wave}
     \partial_{tt}u - c^{2}\bm{\Delta} u = 0 \quad\text{in } U \times (0, T], \qquad
     u(\cdot,0) = u_{0}, \quad \partial_{t}u(\cdot,0) = v_{0},
\end{align}
with $c>0$. It is equivalent to the first-order system
\begin{align}\label{eq:firstordersystem}
  \partial_{t}u + \bm{\nabla}\cdot\bm{j} = 0, \qquad \partial_{t}\bm{j} + c^{2}\bm{\nabla} u = 0, \qquad \bm{\nabla}\cdot\bm{j}(\cdot,0) = -v_0 ,
\end{align}
which conserves the energy $\mathcal E(t) = \int_U c^{2}u^{2} + |\bm{j}|^{2}\,\dd\bm{x}$. The initial flux $\bm{j}_0$ is determined by \eqref{eq:firstordersystem} up to a divergence-free field. Such a field is stationary under \eqref{eq:firstordersystem} and does not affect $u$.

Let $\dx$ and $\dt$ be the lattice spacing and the time step. The velocity set $D_dQ_q$ consists of the velocities $\bm{c}_{\bm{i}} = (\dx/\dt)\,\bm{i}$ with $\bm{i}$ in a reflection-symmetric set $\mathcal V\subset\{-1,0,1\}^{d}$ of size $q$. In lattice units, $\dx = \dt = 1$, we write $\bm{c}_{\bm{i}} = \bm{i}$. The weights $w_{\bm{i}}>0$ satisfy
\begin{align}\label{eq:weightconditions}
   \sum_{\bm{i}} w_{\bm{i}} = 1, \qquad \sum_{\bm{i}} w_{\bm{i}}\, i_{\alpha} i_{\beta} = \theta\,\delta_{\alpha\beta}, \qquad w_{\bm{i}} = w_{-\bm{i}} ,
\end{align}
with a number $\theta>0$, which will turn out to be the squared Courant number $c^{2}\dt^{2}/\dx^{2}$ of the wave schemes. We also use the mixed fourth moment of the weights,
\begin{align}\label{eq:Qdef}
   Q \coloneqq \sum_{\bm{i}}w_{\bm{i}}\,i_\alpha^{2}i_\beta^{2} \qquad (\alpha\ne\beta),
\end{align}
which will control the anisotropy of the leading error. The populations $f_{\bm{i}}$ may take either sign, and we do not divide them by the weights. Their raw moments are
\begin{align}\label{eq:moments}
   M_{\bm{a}} \coloneqq \sum_{\bm{i}} \bm{i}^{\bm{a}} f_{\bm{i}}, \qquad \bm{i}^{\bm{a}} \coloneqq i_1^{a_1}\cdots i_d^{a_d}, \qquad \bm{a}\in\N_0^{d}.
\end{align}
Since $i_\alpha\in\{-1,0,1\}$, one has $i_\alpha^{a} = i_\alpha^{\mathrm{al}(a)}$ with
\begin{align}\label{eq:alias}
   \mathrm{al}(a) \coloneqq \begin{cases} 0 & a = 0,\\ 1 & a \text{ odd},\\ 2 & a\ge 2 \text{ even},\end{cases}
   \qquad\text{hence}\qquad M_{\bm{a}} = M_{\mathrm{al}(\bm{a})} ,
\end{align}
where $\mathrm{al}$ acts on every component of $\bm{a}$. We refer to \eqref{eq:alias} as aliasing. On $D_dQ_{3^{d}}$ the $3^{d}$ moments with $\bm{a}\in\{0,1,2\}^{d}$ form a basis, and on $D_2Q_5$ and $D_3Q_{19}$ a subset of $q$ of them does. Every moment of higher order that a Taylor expansion produces is therefore one of these moments. The lattice Boltzmann equation with a relaxation of the raw moments \cite{dhumieres1992generalized} reads
\begin{align}\label{eq:lbe}
   f_{\bm{i}}(\bm{x}+\bm{c}_{\bm{i}}\dt, t+\dt) = f_{\bm{i}}(\bm{x},t) + \Om_{\bm{i}}(\bm{x},t), \qquad \Om^{M}_{\bm{a}} = \omega_{\bm{a}}\big(M^{\eq}_{\bm{a}} - M_{\bm{a}}\big),
\end{align}
where $\Om^{M}_{\bm{a}}$ is the moment \eqref{eq:moments} of the collision term $\Om_{\bm{i}}$, the number $\omega_{\bm{a}}$ is the relaxation rate of the moment $M_{\bm{a}}$, and the equilibrium moment $M^{\eq}_{\bm{a}}$ is a function of the conserved moments. A moment is conserved if $M^{\eq}_{\bm{a}} = M_{\bm{a}}$. We denote the set of conserved indices by $\mathcal C$ and the conserved moments by $\bm{U} = (M_{\bm{a}})_{\bm{a}\in\mathcal C}$, and we put $\tau_{\bm{a}} \coloneqq 1/\omega_{\bm{a}} - 1/2$. The BGK collision is the case of one relaxation rate $\omega$ for all non-conserved moments.

\subsection{The recursion}\label{sec:recursion}
The construction uses the expansion of the lattice Boltzmann equation in half-step form. This form and its recursive evaluation order by order follow Geier and coworkers \cite{geier2018fourth,boolakee2023new}, who build on the asymptotic analysis of \cite{junk2005asymptotic} and the recursive expansion of Holdych et al.\ \cite{holdych2004truncation}. The equations that result for the conserved moments are the equivalent equations of Dubois \cite{dubois2008equivalent}; we call them modified equations throughout. We derive the recursion in three steps.

\paragraph{Step 1: half-step form.} For a function $g$ of $(\bm{x},t)$ we write
\begin{align*}
   g_{\bm{i}\pm} \coloneqq g\Big(\bm{x}\pm\tfrac{\bm{c}_{\bm{i}}\dt}{2},\, t\pm\tfrac{\dt}{2}\Big).
\end{align*}
We shift \eqref{eq:lbe} by half a step in space and time and change the variables from $f_{\bm{i}}$ to $\overline f_{\bm{i}}$. This gives the symmetric form
\begin{align}\label{eq:changeofvariables}
   f_{\bm{i}} = \overline f_{\bm{i}} - \tfrac12\Om_{\bm{i}}
   \qquad\Longrightarrow\qquad
   \overline f_{\bm{i} +} - \overline f_{\bm{i} -} = \tfrac12\big(\Om_{\bm{i} +} + \Om_{\bm{i} -}\big).
\end{align}

\paragraph{Step 2: Taylor expansion and moments.} With $\bm{c}_{\bm{i}}\dt = \bm{i}\,\dx$, the Taylor series of $g_{\bm{i}\pm}$ about $(\bm{x},t)$ is
\begin{align*}
   g_{\bm{i}\pm} = \sum_{m\ge0}\sum_{\bm{n}\in\N_0^{d}} \frac{(\pm1)^{\sigma}}{2^{\sigma}\,m!\,\bm{n}!}\,\dt^{m}\dx^{|\bm{n}|}\,\bm{i}^{\bm{n}}\,\partial_t^{m}\partial_{\bm{x}}^{\bm{n}}g, \qquad \sigma \coloneqq m + |\bm{n}|, \quad \bm{n}! \coloneqq n_1!\cdots n_d! .
\end{align*}
In the difference on the left of \eqref{eq:changeofvariables} only the terms with odd $\sigma$ remain, and in the sum on the right only those with even $\sigma$. We multiply by $\bm{i}^{\bm{a}}$, sum over $\bm{i}$ and use the aliasing \eqref{eq:alias} for $\bm{i}^{\bm{a}+\bm{n}}$. With $\Mb_{\bm{a}}$ denoting the moment \eqref{eq:moments} of $\overline{\bm{f}}$, the symmetric form becomes
\begin{align*}
   \sum_{m,\bm{n}} \frac{\dt^{m}\dx^{|\bm{n}|}}{2^{\sigma}\,m!\,\bm{n}!}\,\partial_t^{m}\partial_{\bm{x}}^{\bm{n}}\Big\{\big[1-(-1)^{\sigma}\big]\Mb_{\mathrm{al}(\bm{a}+\bm{n})} - \tfrac12\big[1+(-1)^{\sigma}\big]\Om^{M}_{\mathrm{al}(\bm{a}+\bm{n})}\Big\} = 0 .
\end{align*}

\paragraph{Step 3: scaling and orders.} We scale $\dx = \eps$ and $\dt = \eps^{k}$ and expand the collision and equilibrium moments, $\Om^{M}_{\bm{a}} = \sum_{p}\eps^{p}\Om^{M(p)}_{\bm{a}}$ and $M^{\eq}_{\bm{a}} = \sum_p\eps^{p}M^{\eq(p)}_{\bm{a}}$, and likewise $\Mb_{\bm{a}} = \sum_p\eps^{p}\Mb^{(p)}_{\bm{a}}$. The conserved moments are not expanded. The coefficient of $\eps^{r}$ in the last display is, for every $\bm{a}\in\{0,1,2\}^{d}$,
\begin{align}\label{eq:recursionGeneral}
   \sum_{\substack{m,\bm{n},p\\ km+|\bm{n}|+p = r}} \frac{1}{2^{\sigma}\,m!\,\bm{n}!}\,\partial_t^{m}\partial_{\bm{x}}^{\bm{n}}\Big\{\big[1-(-1)^{\sigma}\big]\Mb^{(p)}_{\mathrm{al}(\bm{a}+\bm{n})} - \tfrac12\big[1+(-1)^{\sigma}\big]\Om^{M(p)}_{\mathrm{al}(\bm{a}+\bm{n})}\Big\} = 0 .
\end{align}
The term with $m = 0$ and $\bm{n} = \bm{0}$ is $-\Om^{M(r)}_{\bm{a}}$, and all other terms contain collision moments of order below $r$. Relation \eqref{eq:recursionGeneral} therefore gives $\Om^{M(r)}_{\bm{a}}$ recursively, and it holds as a formal series for any collision. The moments of $\overline{\bm{f}}$ are closed by the relaxation: taking moments of \eqref{eq:changeofvariables} gives $M_{\bm{a}} = \Mb_{\bm{a}} - \tfrac12\Om^{M}_{\bm{a}}$, and \eqref{eq:lbe} gives $M_{\bm{a}} = M^{\eq}_{\bm{a}} - \Om^{M}_{\bm{a}}/\omega_{\bm{a}}$, so that
\begin{align}\label{eq:Mbar}
   \Mb_{\bm{a}} = M^{\eq}_{\bm{a}} - \tau_{\bm{a}}\,\Om^{M}_{\bm{a}} \quad (\bm{a}\notin\mathcal C), \qquad \Mb_{\bm{a}} = M_{\bm{a}} \quad (\bm{a}\in\mathcal C).
\end{align}
For $\bm{a}\in\mathcal C$ the collision moment vanishes, and \eqref{eq:recursionGeneral} is an equation for the conserved fields. We write their time derivatives as
\begin{align}\label{eq:dtexpansion}
   \partial_t U_{\bm{a}} = \sum_{r\ge0}\eps^{r}\,\mathcal R^{(r)}_{\bm{a}}(\bm{U}), \qquad \bm{a}\in\mathcal C,
\end{align}
with differential operators $\mathcal R^{(r)}_{\bm{a}}$ in space, and eliminate every time derivative in \eqref{eq:recursionGeneral} by \eqref{eq:dtexpansion}. The series \eqref{eq:dtexpansion}, truncated at a given order, are the modified equations of the scheme. \Cref{alg:recursion} lists the procedure. As an illustration, in one dimension the first relations are, with the index $a+1$ aliased and $\bm{\varOmega}^{M(0)} = \bm{0}$,
\begin{align}
   k = 1:&\quad \Om^{M(1)}_{a} = \partial_t\Mb^{(0)}_{a} + \partial_x\Mb^{(0)}_{a+1}, \qquad
   \Om^{M(2)}_{a} = \partial_t\Mb^{(1)}_{a} + \partial_x\Mb^{(1)}_{a+1}, \label{eq:ac1}\\
   k = 2:&\quad \Om^{M(1)}_{a} = \partial_x\Mb^{(0)}_{a+1}, \qquad
   \Om^{M(2)}_{a} = \partial_t\Mb^{(0)}_{a} + \partial_x\Mb^{(1)}_{a+1}. \label{eq:dif1}
\end{align}

\begin{algorithm}[t]
\caption{Top-down recursion for a target equation of type \eqref{eq:generalPDE}}
\label{alg:recursion}
\begin{algorithmic}[1]
\Require target equation, velocity set $\mathcal V\subset\{-1,0,1\}^{d}$, maximal order $R$
\State Structure from the type of the equation (\cref{tab:structure}): scaling exponent $k$, conserved set $\mathcal C$.
\State Ansatz $M^{\eq}_{\bm{a}} = \sum_{p}\eps^{p}M^{\eq(p)}_{\bm{a}}(\bm{U})$ for $\bm{a}\in\{0,1,2\}^{d}\setminus\mathcal C$ with undetermined coefficients, relaxation rates $\omega_{\bm{a}}$ unknown.
\State $\Om^{M(0)}_{\bm{a}} \gets 0$, and $\mathcal R^{(0)}_{\bm{a}}$ from order $r = k$ of \eqref{eq:recursionGeneral} for $\bm{a}\in\mathcal C$.
\For{$r = 1,\dots,R$}
   \State $\Om^{M(r)}_{\bm{a}} \gets$ order $r$ of \eqref{eq:recursionGeneral} with \eqref{eq:Mbar} and \eqref{eq:dtexpansion} up to order $r-1$, for $\bm{a}\notin\mathcal C$.
   \State $\mathcal R^{(r)}_{\bm{a}} \gets$ order $r+k$ of \eqref{eq:recursionGeneral}, for $\bm{a}\in\mathcal C$.
   \State Compare $\sum_{s\le r}\eps^{s}\bm{\mathcal R}^{(s)}$ with the target equation and solve the coefficient equations of order $r$ for the unknowns that are still free. If there is no solution, stop: $r$ is the order of the scheme and the unmatched terms are its leading error.
\EndFor
\State \Return equilibrium moments, relaxation rates, scaling, modified equations, order and leading error.
\end{algorithmic}
\end{algorithm}

For a nonlinear target equation the equilibrium moments are nonlinear functions of $\bm{U}$. The same recursion then runs on the jet space: the fields and their spatial derivatives are independent variables, the spatial derivatives in \eqref{eq:recursionGeneral} are total derivatives, and the time derivatives are evaluated by the chain rule with \eqref{eq:dtexpansion}. We refer to this variant as the jet recursion.

\subsection{Solvability test and the structure used for each type of equation}\label{sec:structure}
The comparison step of \cref{alg:recursion} decides the order of the scheme. Our implementation (\cref{sec:pipeline}) performs it as a solvability test. At order $r$ the characteristic polynomial of the truncated modified system in Fourier variables is divided by the symbol of the target equation, and the coefficients of the $\eps^{r}$ part of the remainder are required to vanish. These equations are solved for the unknowns that are still free, by a rank test in the equilibrium coefficients and, where this fails, by polynomial conditions on the relaxation rates. The weights of a velocity set do not enter the test, because the equilibrium coefficients take their place.

\begin{table}[tb]
\centering
\caption{Structure from which the solvability test starts for each type of target equation: scaling exponent $k$ in $\dt = \dx^{k}$, conserved index set $\mathcal C$, order $r$ of \eqref{eq:recursionGeneral} at which the leading equation closes, and order at which the first non-zero correction enters. An elliptic equation is treated as the steady state of the parabolic one in pseudo-time.}
\label{tab:structure}
\begin{tabular}{lcccc}
\toprule
type & $k$ & $\mathcal C$ & closing order $r$ & leading error \\
\midrule
parabolic (elliptic through pseudo-time) & $2$ & $\{\bm{0}\}$ & $2$ & $4$ \\
hyperbolic & $1$ & $\{\bm{0},\bm{e}_1,\dots,\bm{e}_d\}$ & $1$ & $2$ \\
\bottomrule
\end{tabular}
\end{table}

\Cref{tab:structure} lists the structure from which the test starts. We first check the procedure on the parabolic row, where the outcome is the standard scheme, and then justify the hyperbolic row.

\paragraph{Parabolic case.} Let $\mathcal C = \{\bm{0}\}$ with $u = M_{\bm{0}}$ and $k = 2$. The first orders of \eqref{eq:recursionGeneral} read
\begin{align*}
   r = 1,\ \bm{a} = \bm{0}: &\qquad \sum_\gamma\partial_\gamma M^{\eq(0)}_{\bm{e}_\gamma} = 0, \quad\text{which forces } M^{\eq(0)}_{\bm{e}_\gamma} = 0,\\
   r = 1,\ \bm{a} = \bm{e}_\gamma: &\qquad \Om^{M(1)}_{\bm{e}_\gamma} = \sum_\delta\partial_\delta M^{\eq(0)}_{\bm{e}_\gamma+\bm{e}_\delta} \quad\text{by \eqref{eq:dif1}},
\end{align*}
and inserting both into order $r = 2$ for $\bm{a} = \bm{0}$ gives
\begin{align}\label{eq:order2constraint}
   \partial_t u + \sum_{\gamma}\partial_{\gamma}M^{\eq(1)}_{\bm{e}_\gamma} - \sum_{\gamma,\delta}\tau_{\bm{e}_\gamma}\,\partial_{\gamma}\partial_{\delta}M^{\eq(0)}_{\bm{e}_\gamma+\bm{e}_\delta} = 0 .
\end{align}
For the advection--diffusion equation the test returns $M^{\eq(1)}_{\bm{e}_\gamma} = b_\gamma u$ and $M^{\eq(0)}_{\bm{e}_\gamma+\bm{e}_\delta} = \theta\,\delta_{\gamma\delta}\,u$ with $\tau_1\theta = D$ in lattice units, that is $D = (1/\omega_1 - 1/2)\,\theta\,\dx^{2}/\dt$. This is the moment system of the standard advection--diffusion scheme \cite{kruger2017lattice}. In one dimension the recursion also returns the velocity-dependent correction $-\tau_1 b^{2}\dt$ of the diffusivity, which enters two orders higher, at order four of \eqref{eq:recursionGeneral}, and it returns no correction at order three. This is the entry \lq leading error\rq{} of \cref{tab:structure}. In two dimensions we ran the test for $\bm{b} = \bm{0}$ and through its first order only, so the entry rests on the one-dimensional computation. For an elliptic equation we use the parabolic scheme in pseudo-time; we did not run the test separately for this case and do not pursue it in this paper.

\paragraph{Why the hyperbolic row has more conserved moments.} In \eqref{eq:order2constraint} the evolution of the single conserved moment is of first order in time. This is not a feature of the particular equilibrium. Near the wave number zero, the populations of a scheme \eqref{eq:lbe} relax to a state that is determined by the conserved moments alone, so the conserved moments are the only degrees of freedom that evolve slowly, and each of them contributes one time derivative. The next proposition makes this precise for relaxation rates in $(0,2)$.

\begin{proposition}[Order in time of the slow dynamics]\label{prop:orderintime}
Consider the scheme \eqref{eq:lbe} with equilibrium moments that are linear in the conserved moments $\bm{U}$ and with relaxation rates $0<\omega_{\bm{a}}<2$ for every non-conserved moment. Let $\mathbf{G}(\bm{\kappa})$ be its amplification matrix for the mode $e^{\mathrm i\bm{\kappa}\cdot\bm{x}}$ in lattice units.
\begin{enumerate}[label=(\roman*)]
\item The eigenvalue $1$ of $\mathbf{G}(\bm{0})$ is semisimple of multiplicity $|\mathcal C|$, and all other eigenvalues of $\mathbf{G}(\bm{0})$ are the numbers $1-\omega_{\bm{a}}$, of modulus below one. For small $|\bm{\kappa}|$ exactly $|\mathcal C|$ eigenvalues of $\mathbf{G}(\bm{\kappa})$, counted with multiplicity, lie near $1$ (slow branches), and the moduli of all others stay below a constant smaller than one (damped branches).
\item There is a matrix $\mathbf{H}(\bm{\kappa})\in\mathbb C^{|\mathcal C|\times|\mathcal C|}$, analytic near $\bm{\kappa} = \bm{0}$ with $\mathbf{H}(\bm{0}) = \mathbf{I}$, such that every solution in the invariant subspace of the slow branches satisfies $\hat{\bm{U}}^{n+1} = \mathbf{H}(\bm{\kappa})\,\hat{\bm{U}}^{n}$. The slow dynamics is therefore a system of first order in time for the conserved moments, $\partial_t\bm{U} = \dt^{-1}\log\mathbf{H}\,\bm{U}$, of which \eqref{eq:dtexpansion} is the expansion, and the scalar equation for one component obtained by elimination has order in time at most $|\mathcal C|$.
\item With a single conserved moment the slow dynamics is $\partial_t u = \mathcal L(\partial_{\bm{x}})u$, of first order in time, whatever the scaling, the velocity set and the equilibrium. A Cauchy problem with two independent initial data that are both carried by slow branches needs at least two conserved moments.
\end{enumerate}
\end{proposition}
\begin{proof}
The idea is to separate the spectrum of $\mathbf{G}(\bm{\kappa})$ near $\bm{\kappa} = \bm{0}$ into the eigenvalues near $1$ and the rest, and to parametrize the invariant subspace of the former by the conserved moments.

\emph{Part (i).} At $\bm{\kappa} = \bm{0}$ streaming is the identity, and $\mathbf{G}(\bm{0})$ is the collision. In moment coordinates, with the conserved moments first, it is the block triangular matrix
\begin{align*}
   \mathbf{G}(\bm{0}) = \begin{pmatrix} \mathbf{I} & \mathbf{0}\\ \diag(\omega_{\bm{a}})\,\mathbf{E} & \diag(1-\omega_{\bm{a}})\end{pmatrix},
\end{align*}
where $\mathbf{E}$ maps $\bm{U}$ to the equilibrium values of the non-conserved moments and the diagonal blocks are indexed by $\bm{a}\notin\mathcal C$. Its eigenvalues are $1$, with algebraic multiplicity $|\mathcal C|$, and the numbers $1-\omega_{\bm{a}}\in(-1,1)$. The matrix $\mathbf{G}(\bm{0}) - \mathbf{I}$ has the rank of $\diag(\omega_{\bm{a}})$, which is the number of non-conserved moments, so the eigenvalue $1$ is semisimple. The statement for small $|\bm{\kappa}|$ follows from the continuity of the eigenvalues.

\emph{Part (ii).} By (i) there is a circle $\Gamma$ about $1$ that separates the slow from the damped eigenvalues for all small $|\bm{\kappa}|$. The spectral projection onto the invariant subspace of the slow branches,
\begin{align*}
   \mathbf{\Pi}(\bm{\kappa}) = \frac{1}{2\pi\mathrm i}\oint_{\Gamma}\big(z\,\mathbf{I} - \mathbf{G}(\bm{\kappa})\big)^{-1}\,\dd z ,
\end{align*}
is then analytic in $\bm{\kappa}$. The range of $\mathbf{\Pi}(\bm{0})$ is the set of equilibria, on which the map $\mathbf{K}\colon \bm{f}\mapsto\bm{U}$ is bijective, and $\mathbf{K}$ remains bijective on $\ran\mathbf{\Pi}(\bm{\kappa})$ for small $|\bm{\kappa}|$. We put
\begin{align*}
   \mathbf{H}(\bm{\kappa}) \coloneqq \mathbf{K}\,\mathbf{G}(\bm{\kappa})\,\big(\mathbf{K}|_{\ran\mathbf{\Pi}(\bm{\kappa})}\big)^{-1} .
\end{align*}
Since $\ran\mathbf{\Pi}(\bm{\kappa})$ is invariant under $\mathbf{G}(\bm{\kappa})$, every solution in this subspace satisfies $\hat{\bm{U}}^{n+1} = \mathbf{H}\,\hat{\bm{U}}^{n}$. Moreover $\mathbf{H}(\bm{0}) = \mathbf{I}$ by (i), so that $\log\mathbf{H}$ is analytic near $\bm{\kappa} = \bm{0}$. It remains to identify the expansion. The bijectivity of $\mathbf{K}$ means that the slow subspace is the graph of an analytic map from $\bm{U}$ to the non-conserved moments. The recursion, on the other hand, constructs the formal solutions whose non-conserved moments are differential expressions in $\bm{U}$, and it determines them uniquely order by order. The Taylor series of the graph map is such a formal solution and hence the one that the recursion constructs. Consequently \eqref{eq:dtexpansion} is the Taylor series of $\dt^{-1}\log\mathbf{H}$ with $\mathrm i\bm{\kappa} = \dx\,\partial_{\bm{x}}$. Finally, the characteristic polynomial of $\mathbf{H}$ has degree $|\mathcal C|$, which bounds the order in time of the equation obtained by elimination.

\emph{Part (iii).} For $|\mathcal C| = 1$ the matrix $\mathbf{H}$ is a scalar $\lambda(\bm{\kappa})$, and $\mathcal L$ is the operator with the symbol $\dt^{-1}\log\lambda$. Two independent data need a two-dimensional space of slow solutions for every $\bm{\kappa}$, and by (i) the dimension of that space is $|\mathcal C|$.
\end{proof}

For the wave equation the data $u_0$ and $v_0$ travel on the two branches $\lambda_\pm\approx e^{\pm\mathrm i c|\bm{\kappa}|\dt/\dx}$. If both are to be slow branches of a scheme with relaxation rates in $(0,2)$, the scheme has at least two conserved moments by \cref{prop:orderintime}. Relation \eqref{eq:recursionGeneral} for $\bm{a} = \bm{0}$ identifies the first moments as the flux of $u$. Conserving them turns the leading relations into the system \eqref{eq:firstordersystem}, in which one time derivative balances one space derivative. This is the hyperbolic row of \cref{tab:structure}: acoustic scaling $\dt\sim\dx$ and $\mathcal C = \{\bm{0},\bm{e}_1,\dots,\bm{e}_d\}$.

The wave schemes of \cref{sec:derivation} will turn out to require $\omega = 2$, the end point that \cref{prop:orderintime} excludes. The following remark shows what changes there.

\begin{remark}[The end point $\omega_{\bm{a}} = 2$]\label{rem:staggered}
The hypothesis $\omega_{\bm{a}}<2$ cannot be dropped. For $\omega_{\bm{a}} = 2$ the branches that start at $1-\omega_{\bm{a}} = -1$ are not damped, and statements (ii) and (iii) hold only for the branches through $1$. An example is the ordinary $D_1Q_3$ scheme with the single conserved moment $u$, the equilibrium $f^{\eq}_i = w_i u$ with $w_{\pm1} = \theta/2$, $w_0 = 1-\theta$, and the relaxation rate $\omega = 2$ for both non-conserved moments. Its amplification matrix has the characteristic polynomial
\begin{align*}
   (\lambda-1)\big(\lambda^{2} + 2\big[\theta + (1-\theta)\cos\kappa\big]\lambda + 1\big),
\end{align*}
with the roots $1$ and $-e^{\pm\mathrm i\Phi}$, where $\cos\Phi = 1 - 2(1-\theta)\sin^{2}(\kappa/2)$.
On the two branches through $-1$ the staggered field $(-1)^{n}u^{n}$ has the dispersion relation of the leap-frog scheme for the wave equation with $c^{2} = 1-\theta$ in lattice units. For initial populations in the eigenspace of these branches it converges to a solution of that wave equation at second order. The branch through $1$ has $\lambda\equiv1$ and the modified equation $\partial_t u = 0$, in agreement with \cref{prop:orderintime}. Independently of the relaxation rate, a scheme with one conserved moment and a drift in the equilibrium is consistent, on its slow branch, with $\partial_t u + b\,\partial_x u = 0$, which carries one datum, in agreement with (iii). The undamped branch at the relaxation rate two is noted for the $D_1Q_2$ scheme in \cite{bellotti2022finite}.

For the wave schemes of this paper the consequence is the following. They have the conserved moments $u$ and $\bm{j}$ and use $\omega = 2$. The two data are carried by the branches through $1$, to which (ii) applies, and the undamped branches through $-1$ appear as the parasitic factor $\lambda+1$ of the characteristic polynomial \eqref{eq:dispersion2} below.
\end{remark}

\subsection{Equilibria as projections}\label{sec:stabframework}
The stability statements of \cref{sec:analysis} rest on one inner product, which we introduce here. Let
\begin{align*}
   \mathcal V_{\mathrm{eq}} \coloneqq \spn\{\bm{w}, \bm{w}\circ\bm{c}_1,\dots,\bm{w}\circ\bm{c}_d\}\subset\R^{q}, \qquad (\bm{w}\circ\bm{c}_\gamma)_{\bm{i}} \coloneqq w_{\bm{i}}\,i_\gamma ,
\end{align*}
and define, for populations $\bm{f}$, $\bm{g}$ at a node and for lattice functions,
\begin{align}\label{eq:weightedip}
   \langle \bm{f}, \bm{g}\rangle_{\bm{w}} \coloneqq \sum_{\bm{i}}\frac{f_{\bm{i}}g_{\bm{i}}}{w_{\bm{i}}}, \qquad \|\bm{f}\|_{\bm{w}}^{2} \coloneqq \langle \bm{f},\bm{f}\rangle_{\bm{w}}, \qquad \|\bm{f}\|_{\bm{w},h}^{2} \coloneqq \dx^{d}\sum_{\bm{x}}\|\bm{f}(\bm{x})\|_{\bm{w}}^{2}.
\end{align}
We call $\|\cdot\|_{\bm{w},h}$ the kinetic norm. For scalar and vector-valued lattice functions $g$ we write $\|g\|_{\ell^{2}}^{2} \coloneqq \dx^{d}\sum_{\bm{x}}|g(\bm{x})|^{2}$. By \eqref{eq:weightconditions} the generating vectors of $\mathcal V_{\mathrm{eq}}$ are orthogonal with $\|\bm{w}\|_{\bm{w}}^{2} = 1$ and $\|\bm{w}\circ\bm{c}_\gamma\|_{\bm{w}}^{2} = \theta$. The orthogonal projection onto $\mathcal V_{\mathrm{eq}}$ is therefore
\begin{align}\label{eq:projection}
   (\mathbf{P} \bm{f})_{\bm{i}} = w_{\bm{i}}\Big(u + \frac{\bm{c}_{\bm{i}}\cdot\bm{j}}{\theta}\Big), \qquad u = \sum_{\bm{i}}f_{\bm{i}}, \quad j_\gamma = \sum_{\bm{i}}i_\gamma f_{\bm{i}}, \qquad \|\mathbf{P} \bm{f}\|_{\bm{w}}^{2} = u^{2} + \frac{|\bm{j}|^{2}}{\theta}.
\end{align}
We say that an equilibrium has the projection property if it is of the form \eqref{eq:projection} for some weights with \eqref{eq:weightconditions}.
\begin{proposition}[Non-expansive collisions]\label{prop:nonexpansive}
For the collision $\bm{f}\mapsto \bm{f} + \omega(\mathbf{P} \bm{f} - \bm{f})$ with the projection \eqref{eq:projection},
\begin{align}\label{eq:collisionnorm}
   \|\bm{f} + \omega(\mathbf{P} \bm{f} - \bm{f})\|_{\bm{w}}^{2} = \|\mathbf{P} \bm{f}\|_{\bm{w}}^{2} + (1-\omega)^{2}\|(\mathbf{I}-\mathbf{P})\bm{f}\|_{\bm{w}}^{2} ,
\end{align}
which is at most $\|\bm{f}\|_{\bm{w}}^{2}$ for all $\bm{f}$ if and only if $0\le\omega\le2$, with equality for all $\bm{f}$ if and only if $\omega\in\{0,2\}$.
\end{proposition}
\begin{proof}
We have $\bm{f} + \omega(\mathbf{P} \bm{f} - \bm{f}) = \mathbf{P} \bm{f} + (1-\omega)(\mathbf{I}-\mathbf{P})\bm{f}$, and $\mathbf{P} \bm{f}\perp(\mathbf{I}-\mathbf{P})\bm{f}$ in $\langle\cdot,\cdot\rangle_{\bm{w}}$. The theorem of Pythagoras gives \eqref{eq:collisionnorm} and, for $\omega = 0$, $\|\bm{f}\|_{\bm{w}}^{2} = \|\mathbf{P} \bm{f}\|_{\bm{w}}^{2} + \|(\mathbf{I}-\mathbf{P})\bm{f}\|_{\bm{w}}^{2}$. The two expressions compare as $(1-\omega)^{2}$ and $1$.
\end{proof}
In words, the collision contracts the part of $\bm{f}$ outside the equilibrium space by the factor $|1-\omega|$, and for $\omega = 2$ it reflects this part. Streaming permutes the values of each population over the periodic lattice and is an isometry of $\|\cdot\|_{\bm{w},h}$. A scheme whose equilibrium has the projection property and whose relaxation rate lies in $[0,2]$ is therefore stable in the kinetic norm. For the mode $e^{\mathrm i\bm{\kappa}\cdot\bm{x}}$ its amplification matrix is
\begin{align}\label{eq:Gprojection}
   \mathbf{G}(\bm{\kappa}) = \diag\big(e^{-\mathrm i\bm{\kappa}\cdot\bm{c}_{\bm{i}}}\big)\big(\mathbf{I} + \omega(\mathbf{P} - \mathbf{I})\big).
\end{align}
This is the weighted $L^{2}$ stability structure of Banda, Yong and Klar \cite{banda2006stability} and Junk and Yong \cite{junk2009weighted}, see also \cite{bouchut1999construction}; we verify it for the equilibria of this paper. It also selects the equilibrium where the recursion leaves a choice (\cref{sec:nonlinear_scheme}).

\subsection{Status of the computer-assisted steps}\label{sec:status}
Several statements below rely on computations that were done by computer, and we distinguish two kinds. The first kind are identities between polynomials or rational functions in the symbols $\theta$, $\tau_{\bm{a}}$, $\omega$, the weights and the wave numbers, which a computer algebra system evaluates exactly. The coefficients of the modified equations returned by \cref{alg:recursion} (\cref{lem:wave1d,lem:waved,lem:quasilinear}), the characteristic polynomials and their factorizations in \cref{sec:stability1d}, and the row identities in the proof of \cref{prop:leapfrog} are of this kind. They can be reproduced with the generator of \cref{sec:pipeline}, and we count them as proofs; the proofs say where such an identity is used. The second kind are observations in floating-point arithmetic: spectral radii on a grid of wave numbers, eigenvalue expansions evaluated numerically, and the runs of \cref{sec:verification}. These support no statement that is labelled as a theorem, proposition, lemma or corollary. Where we report them, we say that a property is observed, and we place it in a remark or in the running text.

\section{The wave schemes}\label{sec:derivation}

We now apply the construction of \cref{sec:construction} to the wave equation, with the structure of the hyperbolic row of \cref{tab:structure}. \Cref{sec:wave1d} treats one space dimension, where every step can be followed by hand, \cref{sec:schemed} the schemes in $d$ dimensions, and \cref{sec:nonlinear_scheme} a nonlinear flux. \Cref{sec:summary} summarizes which properties of the resulting schemes are derived from the equation, which are imposed and which are chosen.

\subsection{One dimension}\label{sec:wave1d}
Let $d=1$ and $\mathcal C = \{0,1\}$ with $u = M_0$ and $j = M_1$. We use the acoustic scaling $\dx = \dt = \eps$ in the expansion and the collision
\begin{align}\label{eq:collision1d}
   \Om^{M}_0 = \Om^{M}_1 = 0, \qquad \Om^{M}_2 = \omega_2\big(\theta u - M_2\big), \qquad \tau_2 = \frac1{\omega_2} - \frac12 ,
\end{align}
in which the second equilibrium moment is $\theta u$ with a parameter $\theta$ that is still free. The equilibrium populations are $\mathbf{M}^{-1}(u,j,\theta u)^{\top}$, where the moment matrix $\mathbf{M}$ has the rows $(1,1,1)$, $(-1,0,1)$, $(1,0,1)$ and acts on $(f_{-1},f_0,f_1)$. In lattice units the scheme reads
\begin{align}\label{eq:feq1d}
   f^{\eq}_{i} = w_i\Big(u + \frac{i\,j}{\theta}\Big), \quad w_{\pm1} = \frac\theta2,\ w_0 = 1-\theta, \qquad f_i(x+i,t+1) = f_i(x,t) + \omega_2\big(f^{\eq}_i - f_i\big)(x,t) .
\end{align}

\begin{lemma}[Modified equations of the $D_1Q_3$ wave scheme]\label{lem:wave1d}
\Cref{alg:recursion} applied to \eqref{eq:collision1d} yields, with the aliasing $M_3 = M_1$ and $M_4 = M_2$,
\begin{align}
   \Om^{M(1)}_2 &= (1-\theta)\partial_x j, \;\;
   \Om^{M(2)}_2 = \tau_2\theta(1-\theta)\partial_{xx} u, \;\;
   \Om^{M(3)}_2 = (1-\theta)\tfrac{24\tau_2^{2}\theta - 12\tau_2^{2} - 1}{12}\partial_{xxx} j, \label{eq:omega2rec}\\[2pt]
   \partial_t u + \partial_x j &= \eps^{2}\,\frac{1-\theta}{12}\,\partial_{xxx} j + \eps^{3}\,\frac{\tau_2\,\theta(1-\theta)}{12}\,\partial_{xxxx}u + \mathcal O(\eps^{4}), \label{eq:modeq_u}\\
   \partial_t j + \theta\,\partial_x u &= \eps\,\tau_2(1-\theta)\,\partial_{xx} j + \eps^{2}\,\theta(1-\theta)\frac{6\tau_2^{2}-1}{6}\,\partial_{xxx} u \nonumber\\
   &\quad + \eps^{3}\,\tau_2(1-\theta)\frac{24\tau_2^{2}\theta - 12\tau_2^{2} - 4\theta + 1}{12}\,\partial_{xxxx} j + \mathcal O(\eps^{4}). \label{eq:modeq_j}
\end{align}
Eliminating $j$ gives
\begin{align}\label{eq:modeq_wave}
   \partial_{tt}u - \theta\,\partial_{xx}u &= \eps\,\tau_2(1-\theta)\,\partial_t\partial_{xx}u + \eps^{2}\,\theta(1-\theta)\frac{1-12\tau_2^{2}}{12}\,\partial_{xxxx}u \nonumber\\
   &\quad + \eps^{3}\,\tau_2(1-\theta)\frac{24\tau_2^{2}\theta - 12\tau_2^{2} - 3\theta + 1}{12}\,\partial_t\partial_{xxxx}u + \mathcal O(\eps^{4}).
\end{align}
\end{lemma}
\begin{proof}
We follow the first two orders by hand and take the remaining coefficients from the computer algebra implementation of \cref{alg:recursion} (\cref{sec:status}).

\emph{Leading order.} Order $r=1$ of \eqref{eq:recursionGeneral} for the conserved indices $a\in\{0,1\}$ is \eqref{eq:ac1} with $\Om^{M(1)}_a = 0$, $\Mb^{(0)}_0 = u$, $\Mb^{(0)}_1 = j$ and $\Mb^{(0)}_2 = \theta u$. It gives
\begin{align*}
   \partial_t u + \partial_x j = 0, \qquad \partial_t j + \theta\,\partial_x u = 0
\end{align*}
at leading order.

\emph{Collision moments.} For $a=2$ we have $\Mb^{(0)}_2 = \theta u$ and, by aliasing, $\Mb^{(0)}_3 = j$. Relation \eqref{eq:ac1} and the leading-order equation for $u$ give
\begin{align*}
   \Om^{M(1)}_2 = \theta\,\partial_t u + \partial_x j = (1-\theta)\,\partial_x j .
\end{align*}
At the next order \eqref{eq:Mbar} gives $\Mb^{(1)}_2 = -\tau_2\Om^{M(1)}_2$, and $\Mb^{(1)}_3 = 0$ because $j$ is not expanded. Hence, by \eqref{eq:ac1} and the leading-order equation for $j$,
\begin{align*}
   \Om^{M(2)}_2 = -\tau_2(1-\theta)\,\partial_t\partial_x j = \tau_2\,\theta(1-\theta)\,\partial_{xx}u .
\end{align*}
These are the first two entries of \eqref{eq:omega2rec}.

\emph{First correction.} For $a=1$ the $\eps^{2}$ terms of \eqref{eq:recursionGeneral} are $\mathcal R^{(1)}_1 + \partial_x\Mb^{(1)}_2 = 0$, that is
\begin{align*}
   \mathcal R^{(1)}_1 = \tau_2(1-\theta)\,\partial_{xx}j ,
\end{align*}
which is the $\eps$ term of \eqref{eq:modeq_j}. For $a = 0$ the same order gives $\mathcal R^{(1)}_0 = 0$.

\emph{Higher orders.} The coefficients of $\eps^{2}$ and $\eps^{3}$ in \eqref{eq:modeq_u} and \eqref{eq:modeq_j} and the third entry of \eqref{eq:omega2rec} are the output of the computer algebra implementation. As a check, the symbol of \eqref{eq:modeq_wave} vanishes on the series expansion of the slow roots of the exact characteristic polynomial \eqref{eq:charpoly} through the order shown, and the $\eps^{2}$ coefficient at $\tau_2 = 0$ is obtained independently by hand in \eqref{eq:thetaexpansion}.

\emph{Elimination.} Applying $\partial_t$ to \eqref{eq:modeq_u} and substituting \eqref{eq:modeq_j} for $\partial_t j$ gives \eqref{eq:modeq_wave}. At order $\eps$, for instance, $-\partial_x\partial_t j$ contributes $-\eps\tau_2(1-\theta)\partial_{xxx}j$, which equals $\eps\tau_2(1-\theta)\partial_t\partial_{xx}u$ up to terms of higher order. At order $\eps^{2}$ the two contributions add up as
\begin{align*}
   -\theta(1-\theta)\frac{6\tau_2^{2}-1}{6}\,\partial_{xxxx}u - \theta\,\frac{1-\theta}{12}\,\partial_{xxxx}u = \theta(1-\theta)\frac{1-12\tau_2^{2}}{12}\,\partial_{xxxx}u ,
\end{align*}
as claimed.
\end{proof}

The modified equation \eqref{eq:modeq_wave} shows what the wave equation fixes. The leading terms agree with \eqref{eq:wave} if $\theta$ is the squared Courant number, and the term of order $\eps$ is a damping that vanishes only for $\tau_2 = 0$.

\begin{corollary}[Wave scheme]\label{cor:wave1d}
Choose $\theta = c^{2}\dt^{2}/\dx^{2}$ and $\omega_2 = 2$, that is $\tau_2 = 0$. Then, in lattice units,
\begin{align}\label{eq:wave_consistency}
   \partial_{tt}u - \theta\,\partial_{xx}u = \eps^{2}\,\frac{\theta(1-\theta)}{12}\,\partial_{xxxx}u + \mathcal O(\eps^{4}).
\end{align}
The scheme is second-order consistent with \eqref{eq:wave}, and its leading error is dispersive. For $\tau_2>0$ it is first-order consistent with \eqref{eq:wave} and second-order consistent with the damped wave equation $\partial_{tt}u - c^{2}\partial_{xx}u = \nu\,\partial_t\partial_{xx}u$ with $\nu = \tau_2(1-\theta)\,\dx^{2}/\dt$.
\end{corollary}
\begin{proof}
Both statements are read off \eqref{eq:modeq_wave}: for $\tau_2 = 0$ the terms of order $\eps$ and $\eps^{3}$ vanish, and for $\tau_2>0$ the term of order $\eps$ is the damping term with the stated coefficient.
\end{proof}

The solvability test of \cref{sec:structure} arrives at the same scheme without the ansatz \eqref{eq:collision1d}. With conserved $u$ and $j$ and an undetermined second equilibrium moment it returns $M^{\eq}_2 = \theta u$ with $\theta = c^{2}\dt^{2}/\dx^{2}$ at order zero and $\tau_2 = 0$ at order one. It stops at order two with the unmatched term $\theta(1-\theta)/12\,\partial_x^{4}u$, in agreement with \eqref{eq:wave_consistency}. The test treats $\theta$ as generic and therefore does not detect the exceptional value $\theta = 1$, at which the unmatched term vanishes; we return to it in \cref{prop:axis}.

\subsection{The schemes in \texorpdfstring{$d$}{d} dimensions}\label{sec:schemed}
Let $\mathcal C = \{\bm{0},\bm{e}_1,\dots,\bm{e}_d\}$ with $u = M_{\bm{0}}$ and $j_\gamma = M_{\bm{e}_\gamma}$. We use the acoustic scaling and weights with \eqref{eq:weightconditions}, and we let all non-conserved raw moments relax with a common relaxation rate $\omega$, $\tau = 1/\omega - 1/2$, towards the moments of the equilibrium
\begin{align}\label{eq:feqd}
   f^{\eq}_{\bm{i}} = w_{\bm{i}}\Big(u + \frac{\bm{c}_{\bm{i}}\cdot\bm{j}}{\theta}\Big), \qquad
   f_{\bm{i}}(\bm{x} + \bm{c}_{\bm{i}}, t+1) = f_{\bm{i}}(\bm{x},t) + \omega\big(f^{\eq}_{\bm{i}} - f_{\bm{i}}\big)(\bm{x},t).
\end{align}
This equilibrium is the projection \eqref{eq:projection}, and it is the linearization at rest of the equilibrium of the isothermal lattice BGK scheme. We denote the weights of the rest velocity, of the axis velocities, of the velocities with two non-zero components and of those with three by $w_0$, $w_{\mathrm a}$, $w_{\mathrm d}$ and $w_{\mathrm c}$. On $D_3Q_{27}$, with $6$ axis, $12$ edge and $8$ corner velocities,
\begin{align}\label{eq:thetaQ}
   \theta = 2w_{\mathrm a} + 8w_{\mathrm d} + 8w_{\mathrm c}, \qquad Q = 4w_{\mathrm d} + 8w_{\mathrm c},
\end{align}
and $D_3Q_{19}$ is the case $w_{\mathrm c} = 0$. On $D_2Q_9$ one has $\theta = 2w_{\mathrm a} + 4w_{\mathrm d}$ and $Q = 4w_{\mathrm d}$, and $D_2Q_5$ is the case $w_{\mathrm d} = 0$. On $D_2Q_9$ the non-conserved equilibrium moments of \eqref{eq:feqd} are
\begin{align*}
   M^{\eq}_{20} = M^{\eq}_{02} = \theta u, \qquad M^{\eq}_{11} = 0, \qquad M^{\eq}_{21} = \frac{Q}{\theta}\,j_2, \quad M^{\eq}_{12} = \frac{Q}{\theta}\,j_1, \qquad M^{\eq}_{22} = Q\,u .
\end{align*}
Only the second moments $M^{\eq}_{2\bm{e}_\gamma} = \theta u$ are returned by the solvability test; the higher equilibrium moments are prescribed by \eqref{eq:feqd}. We come back to this distinction in \cref{sec:summary}.

\begin{lemma}[Modified equations in $d\in\{1,2,3\}$]\label{lem:waved}
For the scheme \eqref{eq:feqd}, \cref{alg:recursion} yields
\begin{align}
   \partial_t u + \bm{\nabla}\cdot\bm{j} &= \mathcal O(\eps^{2}), \label{eq:modeqd_u}\\
   \partial_t j_\alpha + \theta\,\partial_\alpha u &= \eps\,\tau\,B_\alpha + \mathcal O(\eps^{2}), \label{eq:modeqd_j}\\
   B_\alpha &\coloneqq (1-\theta)\,\partial_{\alpha\alpha}j_\alpha + \frac{Q}{\theta}\sum_{\beta\ne\alpha}\partial_{\beta\beta}j_\alpha + \Big(\frac{2Q}{\theta}-\theta\Big)\sum_{\beta\ne\alpha}\partial_{\alpha}\partial_{\beta}j_\beta , \nonumber\\
   \partial_{tt}u - \theta\,\bm{\Delta} u &= -\eps\,\tau\,\bm{\nabla}\cdot\bm{B} + \mathcal O(\eps^{2}). \label{eq:modeqd_wave0}
\end{align}
Moreover:
\begin{enumerate}[label=(\roman*)]
\item If $\tau = 0$ or $Q = \theta/3$, then
\begin{align}\label{eq:modeqd_wave}
   \partial_{tt}u - \theta\,\bm{\Delta} u &= -\eps\,\tau\,\bm{\nabla}\cdot\bm{B} \nonumber\\
   &\quad + \eps^{2}\,\frac{1-12\tau^{2}}{6}\Big[\frac{\theta(1-\theta)}{2}\sum_{\alpha}\partial_{\alpha}^{4}u + \big(3Q - \theta^{2}\big)\sum_{\alpha<\beta}\partial_{\alpha\alpha}\partial_{\beta\beta}u\Big] + \mathcal O(\eps^{3}).
\end{align}
\item If $Q = \theta/3$, then $\bm{B} = \tfrac13\bm{\Delta}\bm{j} + (\tfrac23-\theta)\bm{\nabla}(\bm{\nabla}\cdot\bm{j})$, the $\eps$ term of \eqref{eq:modeqd_wave} is $\eps\,\tau(1-\theta)\,\partial_t\bm{\Delta} u$, and the bracket of the $\eps^{2}$ term equals $\tfrac{\theta(1-\theta)}{2}\bm{\Delta}^{2}u$.
\end{enumerate}
\end{lemma}
\begin{proof}
Equations \eqref{eq:modeqd_u}, \eqref{eq:modeqd_j} and the $\eps^{2}$ term of \eqref{eq:modeqd_wave} are the output of the recursion with symbolic weights (\cref{sec:status}). The $\eps$ term of the equation for $u$ follows from \eqref{eq:modeqd_u} and \eqref{eq:modeqd_j}:
\begin{align*}
   \partial_{tt}u = -\partial_t\bm{\nabla}\cdot\bm{j} + \mathcal O(\eps^{2}) = \theta\,\bm{\Delta} u - \eps\,\tau\,\bm{\nabla}\cdot\bm{B} + \mathcal O(\eps^{2}).
\end{align*}
For (ii) we insert $Q = \theta/3$ into $B_\alpha$ and collect the terms,
\begin{align*}
   B_\alpha = \tfrac13\bm{\Delta} j_\alpha + \big(\tfrac23-\theta\big)\partial_{\alpha\alpha}j_\alpha + \big(\tfrac23-\theta\big)\sum_{\beta\ne\alpha}\partial_\alpha\partial_\beta j_\beta = \tfrac13\bm{\Delta} j_\alpha + \big(\tfrac23-\theta\big)\partial_\alpha(\bm{\nabla}\cdot\bm{j}).
\end{align*}
Taking the divergence and using \eqref{eq:modeqd_u} gives
\begin{align*}
   \bm{\nabla}\cdot\bm{B} = (1-\theta)\,\bm{\Delta}(\bm{\nabla}\cdot\bm{j}) = -(1-\theta)\,\bm{\Delta}\partial_t u + \mathcal O(\eps^{2}),
\end{align*}
which is the stated $\eps$ term. In the bracket of the $\eps^{2}$ term, $3Q - \theta^{2} = \theta(1-\theta)$ for $Q = \theta/3$, and $\sum_\alpha\partial_\alpha^{4} + 2\sum_{\alpha<\beta}\partial_{\alpha\alpha}\partial_{\beta\beta} = \bm{\Delta}^{2}$.

As checks that are not part of the proof, the three coefficients of $B_\alpha$ and the two coefficients of the $\eps^{2}$ term were compared with the eigenvalues of the amplification matrix for general weights in several directions of $\bm{\kappa}$, and on $D_2Q_5$ the $\eps^{2}$ term also follows from the exact leap-frog identity of \cref{prop:leapfrog}.
\end{proof}

The $\eps^{2}$ term of \eqref{eq:modeqd_wave} consists of an axis part, which is the one-dimensional error of \eqref{eq:modeq_wave} in every coordinate direction, and a mixed part, which depends on the weights through $Q$. The mixed part decides whether the leading error is isotropic.

\begin{corollary}[Isotropic weight families]\label{cor:waved}
The leading error of the scheme at $\omega=2$ is isotropic if and only if $Q = \theta/3$, that is
\begin{align}\label{eq:isofamilies}
   D_2Q_9:\ w_{\mathrm a} = 4w_{\mathrm d}, \qquad D_3Q_{27}:\ w_{\mathrm a} = 2w_{\mathrm d} + 8w_{\mathrm c}, \qquad D_3Q_{19}:\ w_{\mathrm a} = 2w_{\mathrm d}.
\end{align}
On $D_2Q_9$ this is the one-parameter family $w_0 = 1-\tfrac53\theta$, $w_{\mathrm a} = \tfrac\theta3$, $w_{\mathrm d} = \tfrac\theta{12}$. The standard weights $(4/9,1/9,1/36)$, $(8/27,2/27,1/54,1/216)$ and $(1/3,1/18,1/36)$ are members with $\theta = 1/3$. For every such weight set with positive weights, $\theta = c^{2}\dt^{2}/\dx^{2}$ and $\omega = 2$,
\begin{align}\label{eq:waved_consistency}
   \partial_{tt}u - \theta\,\bm{\Delta} u = \eps^{2}\,\frac{\theta(1-\theta)}{12}\,\bm{\Delta}^{2}u + \mathcal O(\eps^{3})
\end{align}
in lattice units, with the same coefficient in every dimension. For $\omega<2$ the scheme is first-order consistent with \eqref{eq:wave} and second-order consistent with $\partial_{tt}u - c^{2}\bm{\Delta} u = \nu\,\partial_t\bm{\Delta} u$, $\nu = \tau(1-\theta)\dx^{2}/\dt$.
\end{corollary}
\begin{proof}
For $\tau = 0$ the bracket of \eqref{eq:modeqd_wave} is
\begin{align*}
   \frac{\theta(1-\theta)}{2}\,\bm{\Delta}^{2}u + 3\Big(Q - \frac\theta3\Big)\sum_{\alpha<\beta}\partial_{\alpha\alpha}\partial_{\beta\beta}u ,
\end{align*}
and the second term, which is not invariant under rotations, vanishes if and only if $Q = \theta/3$. With the expressions \eqref{eq:thetaQ} for $\theta$ and $Q$ this condition is \eqref{eq:isofamilies}. Equation \eqref{eq:waved_consistency} and the statement for $\omega<2$ are \cref{lem:waved}(i) and (ii) with $\tau = 0$ and $\tau>0$.
\end{proof}

We call the weight sets with \eqref{eq:isofamilies} the isotropic weight families and a scheme \eqref{eq:feqd} with such weights a member of the family. The conditions \eqref{eq:isofamilies} are the classical conditions for isotropic finite-difference Laplacians (\cref{sec:comparison}).

\begin{remark}[The remainder at $\omega = 2$]\label{rem:fourth}
In one dimension the remainder of \eqref{eq:wave_consistency} is of fourth order by \cref{lem:wave1d}. On $D_2Q_5$, which is not a member of the isotropic families, the remainder of \eqref{eq:modeqd_wave} at $\tau = 0$ is of fourth order as well, because $u$ obeys the leap-frog scheme exactly (\cref{prop:leapfrog}), whose modified equation contains only even powers of $\eps$. On $D_2Q_9$, $D_3Q_{19}$ and $D_3Q_{27}$ we observe numerically that the acoustic eigenvalue $\lambda$ of the amplification matrix at $\omega = 2$ satisfies $\lambda^{2} - (2+\sigma)\lambda + 1 = \mathcal O(|\bm{\kappa}|^{6})$ with the even symbol $\sigma$ of \cref{prop:leapfrog}. This leaves no term of order $|\bm{\kappa}|^{5}$ in the dispersion relation, so that the remainder of \eqref{eq:waved_consistency} is of fourth order on these lattices as well. We state this as an observation and do not use it in a proof.
\end{remark}

\paragraph{Outcome of the solvability test.} On $D_2Q_9$ the test of \cref{sec:structure}, with undetermined equilibrium coefficients for all non-conserved moments, returns $M^{\eq}_{2\bm{e}_\gamma} = \theta u$, $\tau_{2\bm{e}_\gamma} = 0$ and the condition $\tau_{11}\,\alpha_{12} = 0$. Here $\tau_{11}$ belongs to the moment $M_{11}$, and $\alpha_{12}$ is the coefficient of $j_1$ in $M^{\eq}_{12}$. The solution set thus has two branches, and the test stops at order two on both, as it does on $D_2Q_5$ and $D_3Q_{19}$. The scheme \eqref{eq:feqd} with $\omega = 2$ lies on the branch $\tau_{11} = 0$. On this branch the equilibrium coefficients of third and fourth order stay free, and they enter only the mixed part of the leading error. In the test these coefficients take the place of the weight moments $\theta$, $Q/\theta$ and $Q$.

\paragraph{Time step and initial data.}
The scheme propagates with the lattice speed $\sqrt\theta$, so the time step is
\begin{align}\label{eq:dtchoice}
   \dt = \frac{\sqrt\theta}{c}\,\dx \qquad(\theta = 1/3 \text{ for the standard weights}).
\end{align}
The initial velocity $v_0$ enters through the initial flux, $\bm{\nabla}\cdot\bm{j}_0 = -v_0$, which has a periodic solution if and only if $v_0$ has zero mean. The populations are initialized at equilibrium,
\begin{align}\label{eq:init}
   f_{\bm{i}}(\bm{x},0) = w_{\bm{i}}\Big(u_0(\bm{x}) + \frac{\bm{c}_{\bm{i}}\cdot\bm{j}_0^{\mathrm{lat}}(\bm{x})}{\theta}\Big), \qquad \bm{j}_0^{\mathrm{lat}} = \frac{\dt}{\dx}\,\bm{j}_0 .
\end{align}
This initialization omits the non-equilibrium part of the second moments, which is of order $\eps$. The first step can still be computed exactly. The collision leaves equilibrium populations unchanged for every relaxation rate, so the first step is a pure streaming step, and a Taylor expansion with \eqref{eq:weightconditions} gives, on every lattice and in lattice units,
\begin{align}\label{eq:startup}
   u^{1}(\bm{x}) = \sum_{\bm{i}}f^{\eq}_{\bm{i}}(\bm{x} - \bm{c}_{\bm{i}},0)
   = u^{0} - \bm{\nabla}\cdot\bm{j}^{0} + \frac\theta2\,\bm{\Delta} u^{0} + \mathcal O(\eps^{3}).
\end{align}
The odd terms in $\bm{c}_{\bm{i}}$ cancel by the symmetry of the weights. The right-hand side agrees with the Taylor expansion $u_0 + \dt\,v_0 + \tfrac12\dt^{2}c^{2}\bm{\Delta} u_0$ of the exact solution up to $\mathcal O(\eps^{3})$. On $D_1Q_3$ and $D_2Q_5$, where $u$ obeys the leap-frog scheme for $n\ge1$ (\cref{prop:leapfrog}), this start-up step gives second-order accuracy for $u$. On the other lattices we observe second-order convergence in the experiments of \cref{sec:verification}.

\subsection{Nonlinear flux}\label{sec:nonlinear_scheme}
We extend the construction to a nonlinear flux. Let $F\in C^{3}$ with $F'>0$ and consider on the periodic box
\begin{align}\label{eq:psystem}
   \partial_t u + \bm{\nabla}\cdot\bm{j} = 0, \qquad \partial_t\bm{j} + \bm{\nabla} F(u) = 0 \qquad\Longleftrightarrow\qquad \partial_{tt}u = \bm{\Delta} F(u),
\end{align}
with the local wave speed $c(u) = \sqrt{F'(u)}$. With the structure of the hyperbolic row of \cref{tab:structure}, the jet recursion of \cref{sec:recursion} requires the equilibrium moments
\begin{align*}
   M^{\eq}_{\bm{0}} = u, \qquad M^{\eq}_{\bm{e}_\gamma} = j_\gamma, \qquad M^{\eq}_{2\bm{e}_\gamma} = F_{\mathrm{lat}}(u), \qquad M^{\eq}_{\bm{e}_\gamma+\bm{e}_\delta} = 0 \quad(\gamma\ne\delta),
\end{align*}
where $F_{\mathrm{lat}} = (\dt/\dx)^{2}F$. These moments fix the populations only on $D_1Q_3$ and $D_2Q_5$. On the velocity sets with diagonal velocities the equilibrium moments of third and fourth order remain free, and we choose them with the help of \cref{prop:nonexpansive}: the linearized collision is non-expansive in a weighted norm if the linearized equilibrium has the projection property. This holds for
\begin{align}\label{eq:feq_quasilinear}
   f^{\eq}_{\bm{i}}(u,\bm{j}) = \frac{w_{\bm{i}}}{\theta}\Big[F_{\mathrm{lat}}(u) + \bm{c}_{\bm{i}}\cdot\bm{j}\Big] \quad(\bm{c}_{\bm{i}}\ne\bm{0}), \qquad
   f^{\eq}_{\bm{0}}(u,\bm{j}) = u - (1-w_0)\,\frac{F_{\mathrm{lat}}(u)}{\theta} ,
\end{align}
which has the required moments and reduces to \eqref{eq:feqd} for $F_{\mathrm{lat}}(u) = \theta u$. We refer to the scheme with this equilibrium as the nonlinear scheme. The equilibrium itself is not new. On $D_1Q_3$ it reads $f^{\eq}_{\pm1} = (F_{\mathrm{lat}}\pm j)/2$, $f^{\eq}_0 = u - F_{\mathrm{lat}}$ and gives the scheme of Dubois for the $p$-system, including the bound $F'_{\mathrm{lat}}\le1$ \cite{dubois2013stable}. On $D_2Q_9$ with the standard weights, $F = gh^{2}/2$ and $\bm{j} = h\bm{u}$ it is, population by population, the shallow-water equilibrium of Salmon \cite{salmon1999lattice} and Zhou \cite{zhou2002lattice,zhou2004lattice} without the terms that are quadratic in the velocity. Our contribution is the following observation on its linearization. For a state $\bar u$ put
\begin{align}\label{eq:localweights}
   \theta(\bar u) \coloneqq F'_{\mathrm{lat}}(\bar u), \qquad
   w_{\bm{i}}(\bar u) \coloneqq w_{\bm{i}}\,\frac{\theta(\bar u)}{\theta}\quad(\bm{c}_{\bm{i}}\ne\bm{0}), \qquad
   w_0(\bar u) \coloneqq 1 - (1-w_0)\,\frac{\theta(\bar u)}{\theta}.
\end{align}
All moving weights are scaled by the same factor. The local weights $(w_{\bm{i}}(\bar u))$ therefore satisfy \eqref{eq:weightconditions} with $\theta(\bar u)$ in place of $\theta$, and they lie on the isotropic family \eqref{eq:isofamilies} if the given weights do. Differentiation of \eqref{eq:feq_quasilinear} gives
\begin{align}\label{eq:linearized_feq}
   \partial_u f^{\eq}_{\bm{i}}(\bar u,\bar{\bm{j}}) = w_{\bm{i}}(\bar u), \qquad
   \partial_{\bm{j}} f^{\eq}_{\bm{i}}(\bar u,\bar{\bm{j}}) = \frac{w_{\bm{i}}\,\bm{c}_{\bm{i}}}{\theta} = \frac{w_{\bm{i}}(\bar u)\,\bm{c}_{\bm{i}}}{\theta(\bar u)} .
\end{align}
Hence the linearization of \eqref{eq:feq_quasilinear} about any state is the linear equilibrium \eqref{eq:feqd} with the weights $\bm{w}(\bar u)$ and the squared Courant number $\theta(\bar u)$: the nonlinearity moves the scheme along the weight family.

An alternative that is common for nonlinear equilibria is a Hermite-type equilibrium,
\begin{align}\label{eq:hermite}
   f^{\eq,\mathrm H}_{\bm{i}}(u,\bm{j}) = w_{\bm{i}}\Big[u + \frac{\bm{c}_{\bm{i}}\cdot\bm{j}}{\theta} + \frac{F_{\mathrm{lat}}(u) - \theta u}{2\theta^{2}}\,\big(|\bm{c}_{\bm{i}}|^{2} - d\,\theta\big)\Big].
\end{align}
For the standard weights it has the same moments up to second order and coincides with \eqref{eq:feq_quasilinear} on $D_1Q_3$. On $D_2Q_9$ and on the three-dimensional sets it differs in the fourth-order moments, and its linearization has the projection property only at $\theta(\bar u) = \theta$. We compare the two equilibria in \cref{sec:stabilitynl}.

\begin{lemma}[Modified equations of the nonlinear wave scheme]\label{lem:quasilinear}
On $D_1Q_3$ the jet recursion gives, with $F = F_{\mathrm{lat}}(u)$, $F' = F'_{\mathrm{lat}}(u)$ and $F'' = F''_{\mathrm{lat}}(u)$,
\begin{align}
   \partial_t u + \partial_x j &= \frac{\eps^{2}}{12}\,\partial_{xx}\big[(1 - F')\,\partial_x j\big] + \mathcal O(\eps^{3}), \label{eq:ql_u}\\
   \partial_t j + \partial_x F &= \eps\,\tau\,\partial_x\big[(1 - F')\,\partial_x j\big] + \eps^{2}\,\frac{1 - 6\tau^{2}}{6}\,\partial_x\Big[(F'-1)\,\partial_{xx}F + F''\,(\partial_x j)^{2}\Big] + \mathcal O(\eps^{3}). \label{eq:ql_j}
\end{align}
On $D_2Q_9$ with the standard weights the $\eps$ term of the flux equation is
\begin{align}\label{eq:ql_2d}
   \eps\,\tau\Big[\tfrac13\bm{\Delta}\bm{j} + \bm{\nabla}\big((\tfrac23 - F')\,\bm{\nabla}\cdot\bm{j}\big)\Big].
\end{align}
For $F = \theta u$ these expressions reduce to those of \cref{lem:wave1d} and \cref{lem:waved}.
\end{lemma}
\begin{proof}
The equations are the output of the jet recursion with a generic function $F$ (\cref{sec:status}). The first-order term of \eqref{eq:ql_j} can be followed by hand as in the proof of \cref{lem:wave1d}: relation \eqref{eq:ac1} for $a = 2$ with $\Mb^{(0)}_2 = F$ gives
\begin{align*}
   \Om^{M(1)}_2 = F'\,\partial_t u + \partial_x j = (1-F')\,\partial_x j ,
\end{align*}
and $\mathcal R^{(1)}_1 = -\partial_x\Mb^{(1)}_2 = \tau\,\partial_x\Om^{M(1)}_2$. The linearization of \eqref{eq:ql_u} and \eqref{eq:ql_j} about a constant state is \eqref{eq:modeq_u} and \eqref{eq:modeq_j} with $\theta = F'$. As a check that is not part of the proof, the orders of the remainders were confirmed in one dimension by residual tests on smooth numerical solutions.
\end{proof}

\begin{corollary}[Consistency of the nonlinear scheme]\label{cor:quasilinear}
On $D_1Q_3$ and for $\omega = 2$ the nonlinear scheme is second-order consistent with \eqref{eq:psystem} for smooth solutions. For $\omega<2$ it is first-order consistent and approximates \eqref{eq:psystem} with the viscosity $\nu(u) = \tau\,(1 - F'_{\mathrm{lat}}(u))\,\dx^{2}/\dt$, which is positive under the sub-characteristic condition $F'_{\mathrm{lat}}(u) < 1$.
\end{corollary}
\begin{proof}
For $\tau = 0$ the right-hand sides of \eqref{eq:ql_u} and \eqref{eq:ql_j} are of order $\eps^{2}$. For $\tau>0$ the term of order $\eps$ in \eqref{eq:ql_j} is $\partial_x[\nu\,\partial_x j]$ in lattice units with $\nu = \tau(1-F')$.
\end{proof}

In two dimensions the first-order term \eqref{eq:ql_2d} is not a scalar viscosity acting on $\bm{j}$. Its divergence, however, is $\eps\,\tau\,\bm{\Delta}\big[(1-F')\,\bm{\nabla}\cdot\bm{j}\big]$, so that the equation for $u$ on $D_2Q_9$ with the standard weights contains the same damping term as in one dimension, with $\partial_{xx}$ replaced by $\bm{\Delta}$. This term vanishes for $\tau = 0$. \Cref{lem:quasilinear} does not state the terms of second order on $D_2Q_9$, so \cref{cor:quasilinear} is restricted to $D_1Q_3$; for the nonlinear scheme on $D_2Q_9$ the orders two and one are an observation of Experiments~1 and~4 in \cref{sec:verification}.

\subsection{Summary: what is derived, imposed and chosen}\label{sec:summary}
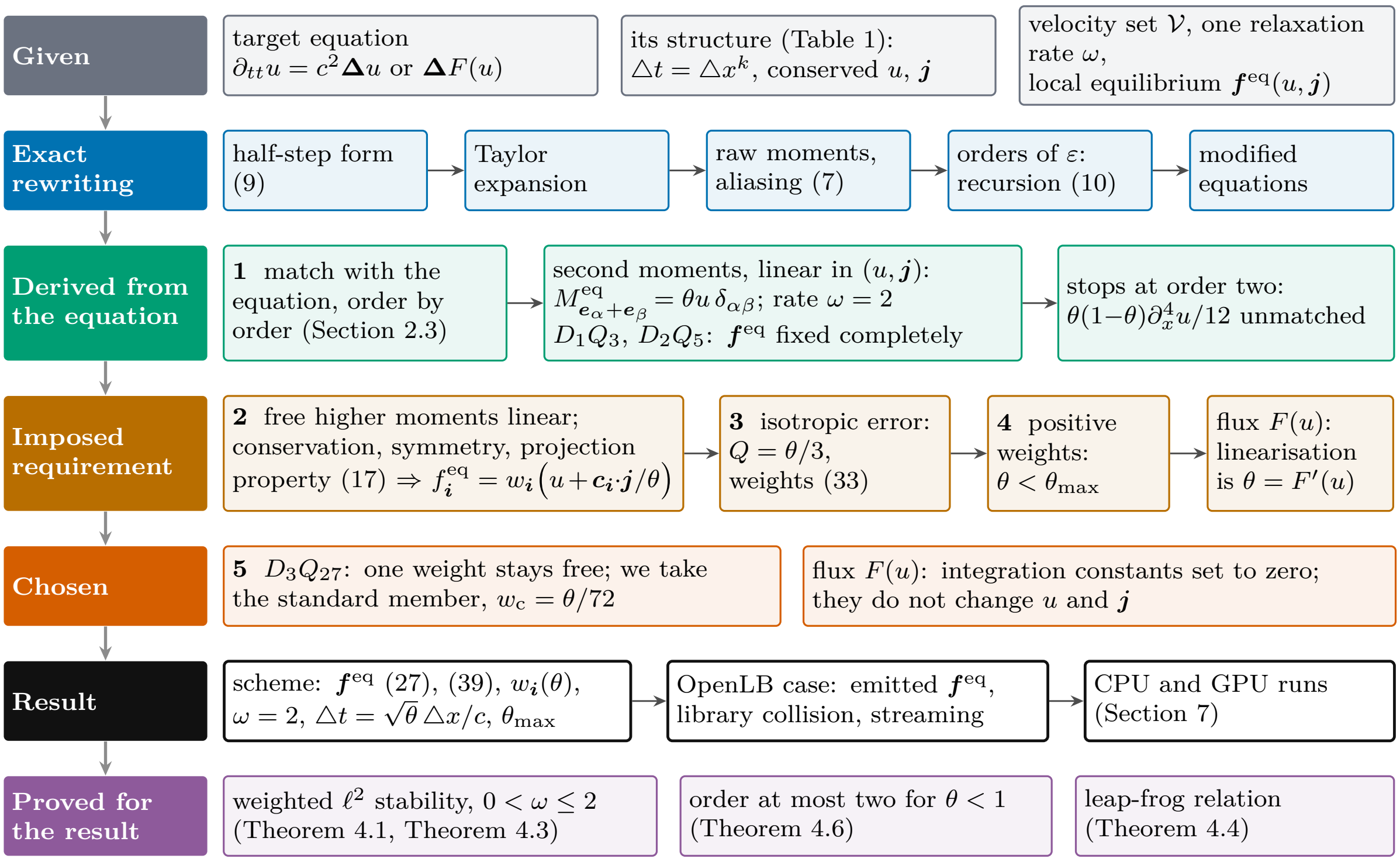
\begin{figure}[tb]
\centering
\begin{tikzpicture}[x=0.994cm,y=1cm,
  every node/.style={font={\scriptsize\hyphenpenalty=10000\relax\exhyphenpenalty=10000\relax},inner sep=2.6pt},
  tag/.style={anchor=west,minimum width=2.3cm,text width=2.12cm,align=left,font=\scriptsize\bfseries,text=white,rounded corners=1.5pt},
  bx/.style={anchor=west,draw=#1,line width=0.6pt,fill=#1!8,rounded corners=1.5pt,align=left},
  ar/.style={-{Stealth[length=4.2pt,width=3.6pt]},line width=0.55pt,draw=black!70},
  sp/.style={-{Stealth[length=4.6pt,width=4pt]},line width=1pt,draw=black!45}]
\definecolor{cGiven}{HTML}{6B7280}
\definecolor{cExact}{HTML}{0072B2}
\definecolor{cDerived}{HTML}{009E73}
\definecolor{cImposed}{HTML}{B86E00}
\definecolor{cChosen}{HTML}{D55E00}
\definecolor{cProved}{HTML}{8E5A9B}
\definecolor{cResult}{HTML}{111111}
\newcommand{\B}[7]{\node[bx=#1,minimum width=#5cm,text width=#5cm-5.6pt,minimum height=#6cm] (#2) at (2.5+#3,#4) {#7};}
\newcommand{\T}[5]{\node[tag,fill=#1,minimum height=#4cm] (#2) at (0,#3) {#5};}
\T{cGiven}{tG}{0}{0.9}{Given}
\B{cGiven}{g1}{0}{0}{4.23}{0.9}{target equation\\ $\partial_{tt}u = c^{2}\bm{\Delta} u$ or $\bm{\Delta} F(u)$}
\B{cGiven}{g2}{4.53}{0}{4.23}{0.9}{its structure (\cref{tab:structure}):\\ $\dt = \dx^{k}$, conserved $u$, $\bm{j}$}
\B{cGiven}{g3}{9.06}{0}{4.24}{0.9}{velocity set $\mathcal V$, one relaxation rate $\omega$,\\ local equilibrium $\bm{f}^{\eq}(u,\bm{j})$}
\T{cExact}{tE}{-1.3}{0.9}{Exact\\ rewriting}
\B{cExact}{e1}{0}{-1.3}{2.3}{0.9}{half-step form\\ \eqref{eq:changeofvariables}}
\B{cExact}{e2}{2.75}{-1.3}{2.3}{0.9}{Taylor\\ expansion}
\B{cExact}{e3}{5.5}{-1.3}{2.3}{0.9}{raw moments,\\ aliasing \eqref{eq:alias}}
\B{cExact}{e4}{8.25}{-1.3}{2.3}{0.9}{orders of $\eps$:\\ recursion \eqref{eq:recursionGeneral}}
\B{cExact}{e5}{11.0}{-1.3}{2.3}{0.9}{modified\\ equations}
\draw[ar] (e1)--(e2); \draw[ar] (e2)--(e3); \draw[ar] (e3)--(e4); \draw[ar] (e4)--(e5);
\T{cDerived}{tD}{-2.8}{1.3}{Derived from\\ the equation}
\B{cDerived}{d1}{0}{-2.8}{3.2}{1.3}{\textbf{1}\; match with the\\ equation, order by\\ order (\cref{sec:structure})}
\B{cDerived}{d2}{3.65}{-2.8}{5.4}{1.3}{second moments, linear in $(u,\bm{j})$:\\ $M^{\eq}_{\bm{e}_\alpha+\bm{e}_\beta}\! = \theta u\,\delta_{\alpha\beta}$; rate $\omega = 2$\\ $D_1Q_3$, $D_2Q_5$: $\bm{f}^{\eq}$ fixed completely}
\B{cDerived}{d3}{9.5}{-2.8}{3.8}{1.3}{stops at order two:\\ $\theta(1{-}\theta)\partial_x^{4}u/12$ unmatched}
\draw[ar] (d1)--(d2); \draw[ar] (d2)--(d3);
\T{cImposed}{tI}{-4.5}{1.3}{Imposed\\ requirement}
\B{cImposed}{i2}{0}{-4.5}{5.2}{1.3}{\textbf{2}\; free higher moments linear;\\ conservation, symmetry, projection\\ property \eqref{eq:projection} $\Rightarrow$ $f^{\eq}_{\bm{i}} = w_{\bm{i}}\big(u + \bm{c}_{\bm{i}}\!\cdot\!\bm{j}/\theta\big)$}
\B{cImposed}{i3}{5.65}{-4.5}{2.6}{1.3}{\textbf{3}\; isotropic error:\\ $Q = \theta/3$,\\ weights \eqref{eq:isofamilies}}
\B{cImposed}{i4}{8.7}{-4.5}{2.05}{1.3}{\textbf{4}\; positive\\ weights:\\ $\theta < \theta_{\max}$}
\B{cImposed}{i5}{11.2}{-4.5}{2.1}{1.3}{flux $F(u)$:\\ linearisation\\ is $\theta = F'(u)$}
\draw[ar] (i2)--(i3); \draw[ar] (i3)--(i4); \draw[ar] (i4)--(i5);
\T{cChosen}{tC}{-6.0}{0.9}{Chosen}
\B{cChosen}{c1}{0}{-6.0}{6.3}{0.9}{\textbf{5}\; $D_3Q_{27}$: one weight stays free; we take\\ the standard member, $w_{\mathrm c} = \theta/72$}
\B{cChosen}{c2}{6.6}{-6.0}{6.7}{0.9}{flux $F(u)$: integration constants set to zero;\\ they do not change $u$ and $\bm{j}$}
\T{cResult}{tR}{-7.3}{0.9}{Result}
\node[bx=cResult,fill=white,line width=0.9pt,minimum width=4.6cm,text width=4.6cm-5.6pt,minimum height=0.9cm] (r1) at (2.5,-7.3) {scheme: $\bm{f}^{\eq}$ \eqref{eq:feqd}, \eqref{eq:feq_quasilinear}, $w_{\bm{i}}(\theta)$,\\ $\omega = 2$, $\dt = \sqrt{\theta}\,\dx/c$, $\theta_{\max}$};
\node[bx=cResult,fill=white,line width=0.9pt,minimum width=4.3cm,text width=4.3cm-5.6pt,minimum height=0.9cm] (r2) at (2.5+5.05,-7.3) {OpenLB case: emitted $\bm{f}^{\eq}$,\\ library collision, streaming};
\node[bx=cResult,fill=white,line width=0.9pt,minimum width=3.5cm,text width=3.5cm-5.6pt,minimum height=0.9cm] (r3) at (2.5+9.8,-7.3) {CPU and GPU runs\\ (\cref{sec:verification})};
\draw[ar] (r1)--(r2); \draw[ar] (r2)--(r3);
\T{cProved}{tP}{-8.6}{0.9}{Proved for\\ the result}
\B{cProved}{p1}{0}{-8.6}{4.9}{0.9}{weighted $\ell^{2}$ stability, $0<\omega\le2$\\ (\cref{thm:stability}, \cref{cor:stabd})}
\B{cProved}{p2}{5.2}{-8.6}{4.2}{0.9}{order at most two for $\theta<1$\\ (\cref{prop:axis})}
\B{cProved}{p3}{9.7}{-8.6}{3.6}{0.9}{leap-frog relation\\ (\cref{prop:leapfrog})}
\foreach \a/\b in {tG/tE,tE/tD,tD/tI,tI/tC,tC/tR,tR/tP}{\draw[sp] (\a.south)--(\b.north);}
\end{tikzpicture}
\caption{The top-down construction of the wave schemes. The color of a row gives the status of its steps: given (grey), exact rewriting of the lattice Boltzmann equation with undetermined equilibrium coefficients (blue), fixed by the target equation (green), solution of requirements that we impose (amber), a choice among the remaining solutions (vermilion), the resulting scheme with its emitted code and the experiments (black), and statements proved for the result in \cref{sec:analysis} (purple). The numbers 1 to 5 are the steps of the generator (\cref{sec:generator}).}
\label{fig:overview}
\end{figure}

\Cref{fig:overview} collects the construction of this section and states the status of each step. We distinguish four kinds of steps.

\emph{Given} are the target equation, its structure from \cref{tab:structure}, the velocity set, and the assumption that the equilibrium is a local function $\bm{f}^{\eq}(u,\bm{j})$ with a single relaxation rate.

\emph{Derived from the equation} are the second equilibrium moments and the relaxation rate. If the second equilibrium moments are unknown functions of $(u,\bm{j})$, the first-order equation of the jet recursion agrees with the target equation for all values of the jet variables only if $M^{\eq}_{\bm{e}_\alpha+\bm{e}_\beta} = \theta u\,\delta_{\alpha\beta}$, up to additive constants that have no effect on $u$ and $\bm{j}$ and that we set to zero. The linearity of the second moments is thus a result, not an assumption. The solvability test confirms this value and returns $\omega = 2$ as the condition for second-order accuracy. On $D_1Q_3$ and $D_2Q_5$ there are no further moments, and the equation alone determines the equilibrium.

\emph{Imposed} are the properties that fix the equilibrium moments of third and fourth order, which the first-order equation does not contain. We require that these moments are linear in $(u,\bm{j})$, that the equilibrium is equivariant under the symmetry group of the velocity set, and that it has the projection property, which is the hypothesis of \cref{thm:stability}. Every solution of these requirements is \eqref{eq:feqd} with one weight per shell of velocities, $\sum_{\bm{i}}w_{\bm{i}} = 1$ and $\sum_{\bm{i}}w_{\bm{i}}i_1^{2} = \theta$. The reason for requiring linearity is that nonlinear higher moments would add amplitude-dependent errors to a linear equation and would leave the linear projection on which the stability theorem rests. We further require an isotropic leading error. The $\eps^{2}$ error at $\tau = 0$ has the axis coefficient $\theta(1-\theta)/12$ and the anisotropy $(Q-\theta/3)/2$, and the requirement that the anisotropy vanishes fixes the remaining weight on $D_2Q_9$ and $D_3Q_{19}$. Finally we require positive weights, which gives the admissible range $\theta<\theta_{\max}$ of \cref{cor:stabd}. For the nonlinear flux the equilibrium \eqref{eq:feq_quasilinear} follows from the requirement that the linearization of an equilibrium of the form $A_{\bm{i}}(u) + \bm{b}_{\bm{i}}\cdot\bm{j}$ at every state is the member with $\theta = F'_{\mathrm{lat}}(u)$. None of these requirements is a consequence of the wave equation.

\emph{Chosen} is the member on $D_3Q_{27}$. There the requirements leave the one-parameter family $w_{\mathrm d} = \theta/12 - 2w_{\mathrm c}$ with $w_{\mathrm c}$ free. We use the member $w_{\mathrm c} = \theta/72$, which passes through the standard weights. The criteria that we examined do not single it out: the largest bound $\theta_{\max}$ is approached for $w_{\mathrm c}\to0$, which is $D_3Q_{19}$, and the degree-six anisotropy of the next error term vanishes, in a numerical evaluation, at $w_{\mathrm c} = \theta/60$. The standard member is therefore a choice and not a result of the construction.

\section{Analysis}\label{sec:analysis}

This section analyses the schemes of \cref{sec:derivation}. We start with the exact dispersion relation in one dimension (\cref{sec:stability1d}) and prove stability in the kinetic norm, first on $D_1Q_3$ (\cref{sec:stability1dthm}) and then on every velocity set (\cref{sec:stabilityd}); both proofs rest on \cref{prop:nonexpansive}. We then relate the scheme at $\omega = 2$ to the leap-frog scheme (\cref{sec:leapfrog}), prove the axis reduction and the order limit (\cref{sec:axis}), quantify the anisotropy of the phase error (\cref{sec:phase}), and treat the linearized nonlinear scheme (\cref{sec:stabilitynl}).

\subsection{Dispersion relation in one dimension}\label{sec:stability1d}
Consider a mode $f_i(x,t) = \hat f_i\,\lambda^{t}e^{\mathrm i\kappa x}$ in lattice units, $\kappa\in[-\pi,\pi]$. The amplification matrix of \eqref{eq:feq1d} is
\begin{align*}
   \mathbf{G}(\kappa) = \diag\big(e^{\mathrm i\kappa},1,e^{-\mathrm i\kappa}\big)\,\mathbf{M}^{-1}\big(\mathbf{I} + \mathbf{S}(\mathbf{E} - \mathbf{I})\big)\mathbf{M}, \qquad \mathbf{S} = \diag(0,0,\omega_2),
\end{align*}
with the equilibrium map $\mathbf{E}\colon(u,j,M_2)\mapsto(u,j,\theta u)$. With $C \coloneqq \cos\kappa$ its characteristic polynomial is
\begin{align}\label{eq:charpoly}
   \lambda^{3} - \big[1 + 2C - \omega_2 C(1-\theta) - \omega_2\theta\big]\lambda^{2} - \big[\omega_2(\theta C - \theta + C + 1) - 2C - 1\big]\lambda - (1-\omega_2) = 0 .
\end{align}
At $\kappa = 0$ the roots are $1,1,1-\omega_2$. For $\omega_2 = 2$ the polynomial factorizes,
\begin{align}\label{eq:dispersion2}
   (\lambda+1)\big(\lambda^{2} - 2a_\kappa\lambda + 1\big) = 0, \qquad a_\kappa \coloneqq 1 - 2\theta\sin^{2}\tfrac{\kappa}{2} .
\end{align}
For $\theta\le1$ all roots then have modulus one, and the acoustic roots are $e^{\pm\mathrm i\Theta}$ with the exact dispersion relation
\begin{align}\label{eq:exactdispersion}
   \cos\Theta(\kappa) = 1 - 2\theta\sin^{2}\tfrac{\kappa}{2} .
\end{align}
The factorization \eqref{eq:dispersion2} and this dispersion relation were obtained by Dhuri et al.\ \cite[App.~E]{dhuri2017numerical}, who identify it with that of the second-order finite-difference scheme. We expand both sides of \eqref{eq:exactdispersion} to fourth order,
\begin{align*}
   1 - \frac{\Theta^{2}}{2} + \frac{\Theta^{4}}{24} + \mathcal O(\Theta^{6}) = 1 - \frac{\theta\kappa^{2}}{2} + \frac{\theta\kappa^{4}}{24} + \mathcal O(\kappa^{6}),
\end{align*}
and insert $\Theta^{4} = \theta^{2}\kappa^{4} + \mathcal O(\kappa^{6})$. This gives
\begin{align}\label{eq:thetaexpansion}
   \Theta^{2} = \theta\kappa^{2} - \frac{\theta(1-\theta)}{12}\,\kappa^{4} + \mathcal O(\kappa^{6}), \qquad \Theta(\kappa) = \sqrt\theta\,\kappa\Big(1 - \frac{1-\theta}{24}\kappa^{2} + \mathcal O(\kappa^{4})\Big).
\end{align}
The first relation is the $\eps^{2}$ coefficient of \eqref{eq:wave_consistency}, obtained here without the recursion. At $\kappa = \pi$ the cubic \eqref{eq:charpoly} factorizes for every relaxation rate,
\begin{align}\label{eq:kpi}
   (\lambda + 1)\big(\lambda^{2} + \omega_2(2\theta-1)\lambda + (\omega_2-1)\big) = 0 .
\end{align}

\subsection{Stability in one dimension}\label{sec:stability1dthm}
\begin{theorem}[$\ell^{2}$ stability and discrete energy]\label{thm:stability}
Let $0<\theta<1$ and $0<\omega_2\le2$, and let $\bm{f}^{n}$ be the populations after $n$ steps of \eqref{eq:feq1d} on the periodic lattice. Then the kinetic norm is non-increasing,
\begin{align}\label{eq:stabilityestimate}
   \|\bm{f}^{n+1}\|_{\bm{w},h} \le \|\bm{f}^{n}\|_{\bm{w},h}, \qquad\text{hence}\qquad \|\bm{f}^{n}\|_{\ell^{2}} \le \sqrt{\frac{w_{\max}}{w_{\min}}}\,\|\bm{f}^{0}\|_{\ell^{2}},
\end{align}
and it is constant for $\omega_2 = 2$. The fields $u^{n} = \sum_i f^{n}_i$ and $j^{n} = \sum_i i f^{n}_i$ satisfy
\begin{align}\label{eq:discreteenergy}
   \theta\,\|u^{n}\|_{\ell^{2}}^{2} + \|j^{n}\|_{\ell^{2}}^{2} \le \theta\,\|\bm{f}^{n}\|_{\bm{w},h}^{2} \le \theta\,\|\bm{f}^{0}\|_{\bm{w},h}^{2},
\end{align}
and for equilibrium initial data the right-hand side equals $\theta\|u^{0}\|_{\ell^{2}}^{2} + \|j^{0}\|_{\ell^{2}}^{2}$.
\end{theorem}
\begin{proof}
For $0<\theta<1$ the weights $(\theta/2,1-\theta,\theta/2)$ are positive, and the equilibrium \eqref{eq:feq1d} is the projection \eqref{eq:projection} for $d=1$. By \cref{prop:nonexpansive} the collision does not increase $\|\bm{f}(x)\|_{\bm{w}}$ at any node for $\omega_2\in(0,2]$ and conserves it for $\omega_2=2$, and streaming is an isometry of $\|\cdot\|_{\bm{w},h}$. This proves the first estimate in \eqref{eq:stabilityestimate} and the conservation at $\omega_2 = 2$. The second estimate follows from
\begin{align*}
   w_{\min}\,\|\bm{f}\|_{\bm{w}}^{2}\le|\bm{f}|^{2}\le w_{\max}\,\|\bm{f}\|_{\bm{w}}^{2} .
\end{align*}
For \eqref{eq:discreteenergy} we use \eqref{eq:projection} at every node,
\begin{align*}
   u^{2} + \frac{j^{2}}{\theta} = \|\mathbf{P} \bm{f}\|_{\bm{w}}^{2} \le \|\bm{f}\|_{\bm{w}}^{2} ,
\end{align*}
with equality for equilibrium populations, multiply by $\theta$ and sum over the nodes.
\end{proof}

We call $\theta\|u^{n}\|_{\ell^2}^{2} + \|j^{n}\|_{\ell^2}^{2}$ the discrete energy; it is the discrete analogue of the energy $\mathcal E$ of \cref{sec:setting} in lattice units. The theorem bounds it by its initial value for equilibrium data. The next proposition shows that the parameter region of the theorem cannot be enlarged, with one exception on the line $\theta = 1$.

\begin{proposition}[Sharpness of the stability region in one dimension]\label{prop:sharp1d}
Consider the scheme \eqref{eq:feq1d} with $\omega_2>0$ on the periodic lattice.
\begin{enumerate}[label=(\roman*)]
\item If $\omega_2>2$ or $\theta>1$, then the spectral radius of $\mathbf{G}(\kappa)$ exceeds one for some $\kappa$.
\item If $\theta = 1$ and $\omega_2 = 2$, then $\mathbf{G}(\pi) = -\mathbf{I} + \mathbf{N}$ with a nilpotent matrix $\mathbf{N}$ of rank one, so that the mode $\kappa = \pi$ carries a Jordan block and $\|\mathbf{G}(\pi)^{n}\|$ grows linearly in $n$.
\item If $\theta = 1$ and $0<\omega_2<2$, then the scheme is stable, with
\begin{align}\label{eq:theta1bound}
   \|f^{n}_{\pm1}\|_{\ell^2}\le\|f^{0}_{\pm1}\|_{\ell^2} + \frac{\omega_2}{2\,\big(1-|1-\omega_2|\big)}\,\|f^{0}_0\|_{\ell^2}, \qquad \|f^{n}_0\|_{\ell^2} = |1-\omega_2|^{n}\,\|f^{0}_0\|_{\ell^2} .
\end{align}
For $\omega_2\ge1$ the constant is $\omega_2/(2(2-\omega_2))$, which is unbounded for $\omega_2\to2$.
\end{enumerate}
\end{proposition}
\begin{proof}
\emph{Part (i).} For $\omega_2>2$ the root $1-\omega_2$ of \eqref{eq:charpoly} at $\kappa=0$ has modulus above one. For $\theta>1$ and $\omega_2\in(0,2]$ we consider the quadratic factor $p(\lambda) = \lambda^{2} + \omega_2(2\theta-1)\lambda + (\omega_2-1)$ of \eqref{eq:kpi}. It satisfies
\begin{align*}
   p(-1) = 2\,\omega_2(1-\theta) < 0 \qquad\text{and}\qquad p(\lambda)\to\infty \ \text{ for } \lambda\to-\infty ,
\end{align*}
so it has a real root below $-1$.

\emph{Parts (ii) and (iii).} For $\theta = 1$ the rest weight vanishes, $w_0=0$, and the collision is
\begin{align*}
   f_0\mapsto(1-\omega_2)\,f_0, \qquad f_{\pm1}\mapsto f_{\pm1} + \frac{\omega_2}{2}\,f_0 .
\end{align*}
The rest population is thus multiplied by $1-\omega_2$ in every step, which is the second relation in \eqref{eq:theta1bound}, and the populations $f_{\pm1}$ are transported with the forcing $\tfrac{\omega_2}{2}f_0$. For $\omega_2<2$ the forcing decays geometrically, and summing the geometric series gives the first relation in \eqref{eq:theta1bound}. For $\omega_2 = 2$ the forcing is $(-1)^{n}f^{0}_0$. The mode $\kappa = \pi$, for which transport is multiplication by $-1$, is then in resonance: in this mode $\mathbf{G}(\pi) = -\mathbf{I} + \mathbf{N}$, where $\mathbf{N}$ maps $f_0$ to $-f_0$ in both moving populations and is nilpotent of rank one. Hence $\mathbf{G}(\pi)^{n} = (-1)^{n}(\mathbf{I} - n\mathbf{N})$, which grows linearly.
\end{proof}

In the plane of $\theta$ and $\omega_2$ the stability region of the $D_1Q_3$ scheme is therefore the rectangle $(0,1]\times(0,2]$ without the corner $(1,2)$. Two numerical illustrations complement the statements. First, the discrete energy itself is not monotone in $n$: in a run with $\theta = 1/2$, $\omega_2 = 2$ and a Gaussian pulse as equilibrium data it increases in a third to a half of the steps, depending on the width of the pulse, while it stays below its initial value. Second, the constant in \eqref{eq:stabilityestimate} is attained: in the unweighted norm, $\max_\kappa\|\mathbf{G}(\kappa)^{4000}\|_2$ at $\omega_2 = 2$ equals $\sqrt{w_{\max}/w_{\min}}$ for the three sampled values $\theta = 0.25$, $0.5$ and $0.9$, namely $2.45$, $1.41$ and $2.12$. At $\theta = 1$ the same quantity is $1.22$ for $\omega_2 = 1$, $141$ for $\omega_2 = 1.99$ and $5.7\cdot10^{3}$ at the corner $\omega_2 = 2$, in line with (ii) and (iii).

\subsection{Stability in \texorpdfstring{$d$}{d} dimensions}\label{sec:stabilityd}
The proof of \cref{thm:stability} uses only the projection property, so it carries over to every velocity set. The condition $\theta<1$, which in one dimension expresses the positivity of the rest weight, becomes a bound on $\theta$ that depends on the lattice.

\begin{corollary}[Stability and time-step bounds in $d$ dimensions]\label{cor:stabd}
For every weight set with positive weights and \eqref{eq:weightconditions} and every $0<\omega\le2$, the scheme \eqref{eq:feqd} satisfies \eqref{eq:stabilityestimate} and
\begin{align}\label{eq:discreteenergyd}
   \theta\,\|u^{n}\|_{\ell^{2}}^{2} + \big\|\,|\bm{j}^{n}|\,\big\|_{\ell^{2}}^{2} \le \theta\,\|\bm{f}^{n}\|_{\bm{w},h}^{2} \le \theta\,\|\bm{f}^{0}\|_{\bm{w},h}^{2},
\end{align}
where $|\bm{j}^{n}|$ is the Euclidean norm of the flux vector at a node, and the kinetic norm is conserved for $\omega = 2$. On a weight family with fixed ratios of the moving weights the ratio $\theta/(1-w_0)$ does not depend on the member; call it $\theta_{\max}$. Then $w_0>0$ is equivalent to
\begin{align}\label{eq:thetamax}
   \theta < \theta_{\max}, \qquad \theta_{\max} = \frac35\ (D_2Q_9),\quad \frac9{19}\ (D_3Q_{27}),\quad \frac12\ (D_3Q_{19},\ D_2Q_5),\quad 1\ (D_1Q_3).
\end{align}
These values hold on the isotropic families \eqref{eq:isofamilies} and on $D_2Q_5$ and $D_1Q_3$; the value for $D_3Q_{27}$ belongs to the ray $w_{\mathrm c} = w_{\mathrm d}/4$ through the standard weights. In terms of the time step \eqref{eq:dtchoice} the bound is $c\,\dt/\dx < \sqrt{\theta_{\max}}$.
\end{corollary}
\begin{proof}
The proof of \cref{thm:stability} uses only \cref{prop:nonexpansive} and the identity $\|\mathbf{P} \bm{f}\|_{\bm{w}}^{2} = u^{2} + |\bm{j}|^{2}/\theta$ of \eqref{eq:projection}, which hold for any velocity set. This gives \eqref{eq:stabilityestimate} and \eqref{eq:discreteenergyd}. For the bounds we express $1-w_0$, the sum of the moving weights, through $\theta$. On the isotropic $D_3Q_{27}$ family, $w_{\mathrm a} = 2w_{\mathrm d}+8w_{\mathrm c}$ and \eqref{eq:thetaQ} give
\begin{align*}
   \theta = 12\,w_{\mathrm d}+24\,w_{\mathrm c}, \qquad 1-w_0 = 6w_{\mathrm a} + 12w_{\mathrm d} + 8w_{\mathrm c} = 24\,w_{\mathrm d}+56\,w_{\mathrm c},
\end{align*}
hence $\theta/(1-w_0) = 18/38$ for $w_{\mathrm c} = w_{\mathrm d}/4$ and $12/24$ for $w_{\mathrm c} = 0$. The other cases are computed in the same way; \cref{tab:thetamax} lists the weights and the resulting values.
\end{proof}

\begin{table}[tb]
\centering
\caption{Weights of the families of \cref{cor:stabd} in terms of $\theta$, the sum $1-w_0$ of the moving weights, the bound $\theta_{\max} = \theta/(1-w_0)$ of the kinetic scheme, and for the leap-frog scheme \eqref{eq:leapfrog} with the same weights the maximum of $-\sigma$, the wave vector at which it is attained and the resulting limit on $\theta$ (\cref{prop:leapfrog}).}
\label{tab:thetamax}
\begin{tabular}{llccccc}
\toprule
 & & \multicolumn{2}{c}{kinetic scheme} & \multicolumn{3}{c}{leap-frog scheme}\\
\cmidrule(lr){3-4}\cmidrule(lr){5-7}
lattice & moving weights & $1-w_0$ & $\theta_{\max}$ & $\max(-\sigma)$ & attained at & limit \\
\midrule
$D_1Q_3$ & $w_{\pm1} = \theta/2$ & $\theta$ & $1$ & $4\theta$ & $\pi$ & $1$\\
$D_2Q_5$ & $w_{\mathrm a} = \theta/2$ & $2\theta$ & $1/2$ & $8\theta$ & $(\pi,\pi)$ & $1/2$\\
$D_2Q_9$ & $w_{\mathrm a} = \theta/3$, $w_{\mathrm d} = \theta/12$ & $5\theta/3$ & $3/5$ & $16\theta/3$ & $(\pi,\pi)$ & $3/4$\\
$D_3Q_{19}$ & $w_{\mathrm a} = \theta/6$, $w_{\mathrm d} = \theta/12$ & $2\theta$ & $1/2$ & $16\theta/3$ & $(\pi,\pi,0)$ & $3/4$\\
$D_3Q_{27}$ & $w_{\mathrm a} = 2\theta/9$, $w_{\mathrm d} = \theta/18$, $w_{\mathrm c} = \theta/72$ & $19\theta/9$ & $9/19$ & $52\theta/9$ & $(\pi,\pi,\pi)$ & $9/13$\\
\bottomrule
\end{tabular}
\end{table}

The corollary is a sufficient condition, and how close it is to the actual stability limit depends on the relaxation rate. At $\omega = 2$ the bound is sharp. This is proved on $D_1Q_3$ (\cref{prop:sharp1d}) and on $D_2Q_5$ (\cref{prop:leapfrog}). On $D_2Q_9$, $D_3Q_{19}$ and $D_3Q_{27}$ it is a numerical observation: a von Neumann scan, which determines the largest $\theta$ with spectral radius one on a grid of wave numbers along the families continued to negative rest weights, returns $\theta_{\max}$, and the unstable mode lies away from the lattice axes, at $\bm{\kappa}\approx(\pi,0.61\pi)$ on $D_2Q_9$. For $\omega<2$ the bound is not sharp on the lattices with diagonal velocities. There the scan gives a limit that increases as $\omega$ decreases and that equals the leap-frog limit of \cref{tab:thetamax} at $\omega = 1$. On $D_2Q_9$ and $D_3Q_{27}$ the scan covers all relaxation rates of \cref{tab:boundary}; on $D_3Q_{19}$ it was made for $\omega<2$ at $\omega = 1.5$ and $\omega = 1$ only, where it gave $0.565$ and $3/4$. Experiment~2 in \cref{sec:exp2} compares these values with limits measured in GPU runs; on $D_2Q_5$ the measured limit is $1/2$ for every relaxation rate.

\subsection{Relation to the leap-frog scheme}\label{sec:leapfrog}
At $\omega = 2$ the one-dimensional scheme has the dispersion relation \eqref{eq:exactdispersion} of the centred second-order finite-difference scheme. We now show that on two lattices the relation is an identity of schemes, and we determine what remains of it on the others. Throughout this subsection $\omega = 2$. We use the lattice Laplacian of the weights and its symbol,
\begin{align}\label{eq:Lw}
   \mathcal L_{\bm{w}} u(\bm{x}) \coloneqq 2\sum_{\bm{i}}w_{\bm{i}}\big[u(\bm{x}+\bm{c}_{\bm{i}}) - u(\bm{x})\big], \qquad \sigma(\bm{\kappa}) = 2\sum_{\bm{i}}w_{\bm{i}}\big(\cos(\bm{\kappa}\cdot\bm{c}_{\bm{i}}) - 1\big).
\end{align}
In one dimension $\mathcal L_{\bm{w}} = \theta\,\delta^{2}$ with $\delta^{2}g(x) = g(x+1) - 2g(x) + g(x-1)$, and we write $\delta_0 g(x) = g(x+1) - g(x-1)$.

\begin{proposition}[Relation to the leap-frog scheme]\label{prop:leapfrog}
Let $\omega = 2$.
\begin{enumerate}[label=(\roman*)]
\item On $D_1Q_3$ and on $D_2Q_5$ the field $u^{n}$ of the scheme satisfies the leap-frog scheme
\begin{align}\label{eq:leapfrog}
   u^{n+1} - 2u^{n} + u^{n-1} = \mathcal L_{\bm{w}} u^{n}, \qquad n\ge1,
\end{align}
exactly and for arbitrary initial populations $\bm{f}^{0}$. On $D_1Q_3$ the first step is
\begin{align}\label{eq:firststep}
   u^{1} = u^{0} + \tfrac12\,\mathcal L_{\bm{w}} u^{0} - \tfrac12\,\delta_0 j^{0} - \tfrac12\,\delta^{2}S^{0}, \qquad S^{0} \coloneqq M_2^{0} - \theta u^{0},
\end{align}
where the non-equilibrium part $S^{0}$ of the initial second moment vanishes for equilibrium data.
\item On $D_2Q_9$, $D_3Q_{19}$ and $D_3Q_{27}$ the first step from equilibrium data with $\bm{j}^{0} = \bm{0}$ is $u^{1} = u^{0} + \tfrac12\mathcal L_{\bm{w}} u^{0}$, and the scheme and the leap-frog scheme \eqref{eq:leapfrog} have the same modified equation through $\mathcal O(\eps^{2})$, namely \eqref{eq:modeqd_wave} with $\tau = 0$.
\item The roots of the leap-frog scheme \eqref{eq:leapfrog} lie on the unit circle if and only if $-\sigma\le4$ (von Neumann condition). Where $-\sigma = 4$ they form the double root $-1$, with the linear growth $u^{n} = (-1)^{n}(a+bn)$, so stability requires $-\sigma<4$. Moreover $-\sigma\le4(1-w_0)$. On $D_1Q_3$ and $D_2Q_5$ this bound is attained, so that the stability condition is $\theta<\theta_{\max}$. On the isotropic families it is $\theta<3/4$ on $D_2Q_9$ and $D_3Q_{19}$ and $\theta<9/13$ on $D_3Q_{27}$ with $w_{\mathrm c} = w_{\mathrm d}/4$.
\end{enumerate}
\end{proposition}
\begin{proof}
The idea for (i) is that the row vector $\bm{1}^{\top}$, which maps the populations to $u$, annihilates the leap-frog polynomial of the amplification matrix. Parts (ii) and (iii) are Taylor expansions and an elementary maximization.

\emph{Part (i).} On $D_1Q_3$ the amplification matrix at $\omega_2 = 2$ satisfies the row identity
\begin{align}\label{eq:rowidentity}
   \bm{1}^{\top}\big(\mathbf{G}^{2} - 2a_\kappa\mathbf{G} + \mathbf{I}\big) = \bm{0}, \qquad \bm{1} = (1,1,1)^{\top},
\end{align}
with $a_\kappa$ from \eqref{eq:dispersion2}. This is an identity between polynomials in $\theta$, $\cos\kappa$ and $\sin\kappa$ and was verified by computer algebra (\cref{sec:status}). Since $\hat u^{n} = \bm{1}^{\top}\mathbf{G}^{n}\hat{\bm{f}}^{0}$ and $2a_\kappa - 2 = \sigma(\kappa)$, multiplying \eqref{eq:rowidentity} by $\mathbf{G}^{n-1}\hat{\bm{f}}^{0}$ from the right gives
\begin{align*}
   \hat u^{n+1} - (2+\sigma)\,\hat u^{n} + \hat u^{n-1} = 0 \qquad\text{for } n\ge1 \text{ and every } \hat{\bm{f}}^{0},
\end{align*}
which is \eqref{eq:leapfrog} in Fourier variables. On $D_2Q_5$ the same computation gives $\bm{1}^{\top}\big(\mathbf{G}^{2} - (2+\sigma)\mathbf{G} + \mathbf{I}\big) = \bm{0}$, and the characteristic polynomial of $\mathbf{G}$ is
\begin{align}\label{eq:charpolyq5}
   (\lambda-1)(\lambda+1)^{2}\big(\lambda^{2} - (2+\sigma)\lambda + 1\big).
\end{align}
The first step \eqref{eq:firststep} is $\hat u^{1} = \bm{1}^{\top}\mathbf{G}\hat{\bm{f}}^{0}$, written in the moments of $\bm{f}^{0}$.

\emph{Part (ii).} For equilibrium data with $\bm{j}^{0} = \bm{0}$ the collision leaves $\bm{f}^{0} = \bm{w}\,u^{0}$ unchanged, and streaming gives, by the symmetry of the weights,
\begin{align*}
   u^{1}(\bm{x}) = \sum_{\bm{i}}w_{\bm{i}}\,u^{0}(\bm{x} - \bm{c}_{\bm{i}}) = u^{0}(\bm{x}) + \tfrac12\,\mathcal L_{\bm{w}} u^{0}(\bm{x}).
\end{align*}
For the modified equation of \eqref{eq:leapfrog} we expand both sides in lattice units with $\dx = \dt = \eps$. With $\sum_{\bm{i}}w_{\bm{i}}(\bm{c}_{\bm{i}}\cdot\bm{\nabla})^{2} = \theta\bm{\Delta}$ and $\sum_{\bm{i}}w_{\bm{i}}(\bm{c}_{\bm{i}}\cdot\bm{\nabla})^{4} = \theta\sum_\alpha\partial_\alpha^{4} + 6Q\sum_{\alpha<\beta}\partial_{\alpha\alpha}\partial_{\beta\beta}$ we obtain
\begin{align*}
   \partial_{tt}u + \frac{\eps^{2}}{12}\,\partial_{tttt}u = \theta\,\bm{\Delta} u + \frac{\eps^{2}}{12}\Big[\theta\sum_\alpha\partial_\alpha^{4} + 6Q\sum_{\alpha<\beta}\partial_{\alpha\alpha}\partial_{\beta\beta}\Big]u + \mathcal O(\eps^{4}).
\end{align*}
Eliminating the fourth time derivative by $\partial_{tttt}u = \theta^{2}\bm{\Delta}^{2}u + \mathcal O(\eps^{2})$ gives
\begin{align*}
   \partial_{tt}u - \theta\,\bm{\Delta} u = \frac{\eps^{2}}{12}\Big[\theta(1-\theta)\sum_\alpha\partial_\alpha^{4} + \big(6Q - 2\theta^{2}\big)\sum_{\alpha<\beta}\partial_{\alpha\alpha}\partial_{\beta\beta}\Big]u + \mathcal O(\eps^{4}),
\end{align*}
which is the $\eps^{2}$ term of \eqref{eq:modeqd_wave} at $\tau=0$. By \cref{lem:waved} the kinetic scheme has the same modified equation through this order.

\emph{Part (iii).} The roots of $\lambda^{2} - (2+\sigma)\lambda + 1$ lie on the unit circle if and only if $-4\le\sigma\le0$, with the double root $-1$ at $\sigma = -4$. From \eqref{eq:Lw},
\begin{align*}
   -\sigma = 2\sum_{\bm{i}}w_{\bm{i}}\big(1-\cos(\bm{\kappa}\cdot\bm{c}_{\bm{i}})\big)\le4\,(1-w_0),
\end{align*}
with equality if and only if $\cos(\bm{\kappa}\cdot\bm{c}_{\bm{i}}) = -1$ for every moving velocity. This holds at $\kappa = \pi$ on $D_1Q_3$ and at $\bm{\kappa} = (\pi,\pi)$ on $D_2Q_5$, and it cannot hold when diagonal velocities are present. For the remaining lattices we note that, after summation over the reflections, $-\sigma$ is a polynomial of degree one in each of $\cos\kappa_1,\dots,\cos\kappa_d$, so its maximum is attained at a vertex $\bm{\kappa}\in\{0,\pi\}^{d}$. On the isotropic $D_2Q_9$ family, for example,
\begin{align*}
   -\sigma = 4w_{\mathrm a}(2-\cos\kappa_1-\cos\kappa_2) + 8w_{\mathrm d}(1-\cos\kappa_1\cos\kappa_2),
\end{align*}
with the maximum $16w_{\mathrm a} = 16\theta/3$ at $(\pi,\pi)$. On $D_3Q_{27}$ with $w_{\mathrm c} = w_{\mathrm d}/4$ the maximum is $24w_{\mathrm a} + 32w_{\mathrm c} = 52\theta/9$ at $(\pi,\pi,\pi)$, and on $D_3Q_{19}$ it is $16w_{\mathrm a} + 32w_{\mathrm d} = 16\theta/3$ at $(\pi,\pi,0)$. The condition $\max(-\sigma)<4$ gives the limits stated, which are collected in \cref{tab:thetamax}.
\end{proof}

Statement (i) proves the sharpness of \cref{cor:stabd} on $D_2Q_5$ at $\omega = 2$: by \eqref{eq:charpolyq5} the leap-frog factor is a factor of the characteristic polynomial, and for $\theta>1/2$ it has a root outside the unit circle. At $\theta = 1/2$ the mode $(\pi,\pi)$ has the double root $-1$.

\begin{remark}[No leap-frog identity on the lattices with diagonal velocities]\label{rem:noleapfrog}
On $D_2Q_9$, $D_3Q_{19}$ and $D_3Q_{27}$ the field $u^{n}$ does not satisfy \eqref{eq:leapfrog} in general. We observe this numerically: for the standard weights the row vector $\bm{1}^{\top}\big(\mathbf{G}^{2} - (2+\sigma)\mathbf{G} + \mathbf{I}\big)$ does not vanish at generic $\bm{\kappa}$, and the leap-frog residual of random initial populations is far above rounding level. For smooth equilibrium data the two schemes nevertheless stay close, in accordance with (ii) and \cref{rem:fourth}.
\end{remark}

On the lattices with diagonal velocities the kinetic scheme at $\omega = 2$ thus reproduces the leap-frog scheme with the isotropic stencil to $\mathcal O(\eps^{2})$ but has a stricter time-step limit, as the last two columns of \cref{tab:thetamax} show: $\theta<3/5$ against $\theta<3/4$ on $D_2Q_9$, $9/19$ against $9/13$ on $D_3Q_{27}$ and $1/2$ against $3/4$ on $D_3Q_{19}$.

\subsection{Axis reduction and the order limit}\label{sec:axis}
The leading error $\theta(1-\theta)/12$ of \eqref{eq:waved_consistency} is the same in every dimension. We show that this is not a coincidence: along a lattice axis every scheme of the class reduces exactly to the $D_1Q_3$ scheme, whatever its transverse structure.

\begin{proposition}[Axis reduction]\label{prop:axis}
Let $\mathcal V\subset\{-1,0,1\}^{d}$ be reflection symmetric. Consider a scheme \eqref{eq:lbe} with conserved $u$ and $\bm{j}$, raw-moment relaxation rates $\omega_{\bm{a}}$ and an equilibrium that is linear in $(u,\bm{j})$ with $M^{\eq}_{2\bm{e}_1} = \theta u$. The weights, the other equilibrium moments and the other relaxation rates are arbitrary. Let the initial populations depend on $x_1$ only. Then the transverse sums
\begin{align}\label{eq:axisreduction}
   g_i(x_1,t) \coloneqq \sum_{\bm{i}\in\mathcal V,\ i_1 = i} f_{\bm{i}}(x_1,t), \qquad i\in\{-1,0,1\},
\end{align}
evolve exactly by the $D_1Q_3$ scheme \eqref{eq:feq1d} with the weights $(\theta/2, 1-\theta, \theta/2)$ and the relaxation rate $\omega_2 = \omega_{2\bm{e}_1}$. Consequently:
\begin{enumerate}[label=(\roman*)]
\item The modified equation of every such scheme along a lattice axis is \eqref{eq:modeq_wave} with $\tau_2 = 1/\omega_{2\bm{e}_1} - 1/2$.
\item If $\theta\ne1$, the scheme is consistent with the wave equation to an order of at most two, and of two only for $\omega_{2\bm{e}_1} = 2$. For $\theta = 1$ the reduced scheme has the exact dispersion relation for every relaxation rate: \eqref{eq:charpoly} is $(\lambda - 1 + \omega_2)(\lambda^{2} - 2\lambda\cos\kappa + 1)$. It is power bounded for $\omega_2<2$ and not for $\omega_2 = 2$ (\cref{prop:sharp1d}).
\item Two such schemes with the same $\theta$ and $\omega_{2\bm{e}_1}$ produce the same field $u$ from data with the same transverse sums $\bm{g}$.
\end{enumerate}
\end{proposition}
\begin{proof}
We show that streaming and collision both commute with the transverse sum. On data that depend on $x_1$ only, streaming along $\bm{c}_{\bm{i}}$ is the shift by $i_1$ in $x_1$, so it commutes with the sum \eqref{eq:axisreduction} and moves $g_i$ by $i$. For the collision we consider the moments of $\bm{g}$,
\begin{align*}
   \sum_{i} i^{a}g_i = M_{(a,0,\dots,0)}, \qquad a\in\N_0 ,
\end{align*}
which are raw moments of the full scheme, and the collision relaxes each of them separately. For $a = 0,1$ they are $u$ and $j_1$ and conserved. For $a = 2$ the equilibrium is $\theta u$ and the relaxation rate is $\omega_{2\bm{e}_1}$, and higher $a$ alias to $1$ and $2$. Hence $\bm{g}$ evolves by \eqref{eq:collision1d}, whose equilibrium populations are \eqref{eq:feq1d}.

Statement (i) is \cref{lem:wave1d}, and (iii) is immediate. For (ii), by (i) and \eqref{eq:modeq_wave} an order above two requires
\begin{align*}
   \tau_2\,(1-\theta) = 0 \qquad\text{and}\qquad \theta\,(1-\theta)\,(1-12\tau_2^{2}) = 0 .
\end{align*}
For $\theta\ne1$ the first condition gives $\tau_2 = 0$, and the second is then $\theta(1-\theta)/12\ne0$. The factorization at $\theta = 1$ is a polynomial identity (\cref{sec:status}).
\end{proof}

For a reflection-symmetric equilibrium the hypothesis $M^{\eq}_{2\bm{e}_1} = \theta u$ is no restriction, because the even moment $M_{2\bm{e}_1}$ cannot depend on the odd fluxes. The axis error $\theta(1-\theta)/12$ is thus a property of $D_1Q_3$ that no transverse structure removes. The only exception is $\theta = 1$, the unit Courant number of $D_1Q_3$, where $f^{\eq}_0$ vanishes, the populations $f_{\pm1}$ are transported and the scheme is exact transport for equilibrium data. For the schemes of \cref{sec:schemed} positive weights exclude this exception.

\begin{corollary}[Order limit for positive weights]\label{cor:orderlimit}
For the scheme \eqref{eq:feqd},
\begin{align}\label{eq:thetasum}
   \theta = \sum_{\bm{i}}w_{\bm{i}}\,i_1^{2} = 1 - \sum_{\bm{i}\,:\,i_1 = 0}w_{\bm{i}} .
\end{align}
On $D_2Q_5$, $D_2Q_9$, $D_3Q_{19}$ and $D_3Q_{27}$ every member with positive weights, and on $D_1Q_3$ every member with $w_0>0$, therefore has $\theta<1$ and is consistent with the wave equation to an order of at most two.
\end{corollary}
\begin{proof}
Relation \eqref{eq:thetasum} follows from \eqref{eq:weightconditions} and $i_1^{2}\in\{0,1\}$. Each of the velocity sets named contains a velocity with $i_1 = 0$ whose weight is positive by assumption, so $\theta<1$, and \cref{prop:axis}(ii) applies.
\end{proof}

The ceiling is analogous to the order barrier $p\le\min\{r+s,2r+2,2s\}$ of Iserles and Strang \cite{iserles1983optimal} for stable explicit two-level schemes for $u_t = u_x$, which gives $p\le2$ on the stencil $\{-1,0,1\}$. That barrier concerns two-level schemes and does not cover the present multi-level schemes; our proof does not use it. Two cases lie outside \cref{cor:orderlimit} and \cref{prop:axis}: members with $\theta = 1$ and vanishing or signed weights in $d\ge2$, and collisions with separate relaxation rates for combinations of raw moments such as $M_{20}\pm M_{02}$, for which the hypothesis of a raw-moment collision fails. We come back to both in \cref{sec:conclusion}.

\begin{remark}[Equilibria with derivative terms]\label{rem:nonlocal}
The ceiling concerns local equilibria. If the second equilibrium moment may contain derivatives of $u$, the solvability test of \cref{sec:structure} finds no obstruction up to order four on $D_1Q_3$, with $M^{\eq}_2 = \theta u - \tfrac{\theta(1-\theta)}{12}\,\partial_{xx}u$ at leading order. We evaluated schemes corrected in this way numerically. In one dimension the dispersion error is of fourth order and we observed no instability for $\theta<1$. In two dimensions we tested $D_2Q_9$ with this correction in $M^{\eq}_{20}$ and $M^{\eq}_{02}$, each along its own axis, and with $Q = \theta^{2}/3$, the value at which the cross term of the solvability test vanishes; this scheme is not a member of the isotropic family \eqref{eq:isofamilies}. Its dispersion error is of fourth order in every direction, but we observed a weak instability at $\omega = 2$. These are numerical observations and not statements about all schemes of this kind.
\end{remark}

\subsection{Anisotropy of the phase error}\label{sec:phase}
We quantify the leading error of \cref{lem:waved} for plane waves in two dimensions. This gives the dependence of the phase error on the direction of propagation and a comparison of $D_2Q_5$ with the isotropic $D_2Q_9$ family.

\begin{proposition}[Phase speed in two dimensions]\label{prop:phase}
Let $d = 2$, $\omega = 2$ and $\bm{\kappa} = |\bm{\kappa}|(\cos\varphi,\sin\varphi)$. On the acoustic branch of the modified equation \eqref{eq:modeqd_wave}, the ratio of the numerical to the exact phase speed is
\begin{align}\label{eq:phaseerror}
   \frac{c_{\mathrm{num}}}{c} - 1 &= -\frac{|\bm{\kappa}|^{2}A(\varphi)}{12\,\theta} + \mathcal O(|\bm{\kappa}|^{3}), \\
   A(\varphi) &\coloneqq \frac{\theta(1-\theta)}{2}\big(\cos^{4}\!\varphi + \sin^{4}\!\varphi\big) + \big(3Q - \theta^{2}\big)\cos^{2}\!\varphi\,\sin^{2}\!\varphi , \label{eq:Aphi}
\end{align}
with $\bm{\kappa}$ in lattice units. On the isotropic family, $A = \theta(1-\theta)/2$ for every direction. On $D_2Q_5$, where $Q = 0$,
\begin{align}\label{eq:Aq5}
   A(\varphi) = \frac{\theta(1-\theta)}{2}\Big(1 - \frac{2}{1-\theta}\cos^{2}\!\varphi\,\sin^{2}\!\varphi\Big),
\end{align}
and for $\theta<1/2$ this satisfies $0<A(\varphi)\le\theta(1-\theta)/2$, with equality on the lattice axes.
\end{proposition}
\begin{proof}
We insert the plane wave $u = \exp(\mathrm i(\bm{\kappa}\cdot\bm{x} - \Theta t))$ into \eqref{eq:modeqd_wave} with $\tau = 0$ and $\eps = 1$. The derivatives $\sum_\alpha\partial_\alpha^{4}$ and $\sum_{\alpha<\beta}\partial_{\alpha\alpha}\partial_{\beta\beta}$ become $|\bm{\kappa}|^{4}(\cos^{4}\varphi+\sin^{4}\varphi)$ and $|\bm{\kappa}|^{4}\cos^{2}\varphi\sin^{2}\varphi$, so that
\begin{align*}
   \Theta^{2} = \theta\,|\bm{\kappa}|^{2} - \frac{|\bm{\kappa}|^{4}}{6}\,A(\varphi) + \mathcal O(|\bm{\kappa}|^{5}),
   \qquad\text{hence}\qquad
   \frac{\Theta}{\sqrt\theta\,|\bm{\kappa}|} = 1 - \frac{|\bm{\kappa}|^{2}A(\varphi)}{12\,\theta} + \mathcal O(|\bm{\kappa}|^{3}).
\end{align*}
The left-hand side is $c_{\mathrm{num}}/c$. On the isotropic family $3Q - \theta^{2} = \theta(1-\theta)$, and $\cos^{4}\varphi+\sin^{4}\varphi+2\cos^{2}\varphi\sin^{2}\varphi = 1$. For $Q = 0$ we use $\cos^{4}\varphi+\sin^{4}\varphi = 1-2\cos^{2}\varphi\sin^{2}\varphi$ and collect the terms, which gives \eqref{eq:Aq5}. Since $\cos^{2}\varphi\sin^{2}\varphi\in[0,1/4]$, the bracket in \eqref{eq:Aq5} lies between $1 - 1/(2(1-\theta))$ and $1$, and the lower value is positive for $\theta<1/2$.
\end{proof}

By \cref{rem:fourth} the remainder in \eqref{eq:phaseerror} is in fact $\mathcal O(|\bm{\kappa}|^{4})$ on $D_2Q_5$ and, as a numerical observation, on $D_2Q_9$. The proposition has two consequences. First, at equal $\theta$ the phase error of the $D_2Q_5$ scheme is at most that of the isotropic $D_2Q_9$ member in every direction. It is equal along the axes, as \cref{prop:axis} requires, and at $\theta = 1/3$ it is four times smaller along the diagonals, where $\cos^{2}\varphi\sin^{2}\varphi = 1/4$. What the isotropic family offers instead is a phase error that does not depend on the direction of propagation, and a time step that is larger by the factor $\sqrt{6/5}$ at the limits $\theta_{\max} = 3/5$ and $1/2$. Second, the phase error accumulates in time. After $P$ periods a plane wave has the phase lag $\delta\varphi$, and its relative $\ell^{2}$ error is that of two sine waves shifted by $\delta\varphi$,
\begin{align}\label{eq:phaselag}
   \delta\varphi(P) = 2\pi P\,\frac{|\bm{\kappa}|^{2}A(\varphi)}{12\,\theta}, \qquad \frac{\|u^{n} - u(t_n)\|_{\ell^{2}}}{\|u(t_n)\|_{\ell^{2}}} = 2\,\Big|\sin\frac{\delta\varphi}{2}\Big| ,
\end{align}
up to the higher-order terms of \eqref{eq:phaseerror}. Experiment~3 in \cref{sec:exp3} tests both consequences.

\subsection{Linearized stability of the nonlinear scheme}\label{sec:stabilitynl}
For the nonlinear scheme of \cref{sec:nonlinear_scheme} we prove stability of the linearization about constant states. The proof combines the observation \eqref{eq:linearized_feq} with \cref{cor:stabd}.

\begin{proposition}[Linearized stability]\label{prop:quasilinear_stability}
Let $(\bar u,\bar{\bm{j}})$ be a constant state with $F'_{\mathrm{lat}}(\bar u)>0$. The scheme with the equilibrium \eqref{eq:feq_quasilinear}, linearized about this state, is the linear scheme \eqref{eq:feqd} with the weights \eqref{eq:localweights}. For $0<\omega\le2$ it is stable in the norm $\|\cdot\|_{\bm{w}(\bar u),h}$ if the local weights are positive, that is if
\begin{align}\label{eq:cfl_nl}
   0 < F'_{\mathrm{lat}}(\bar u) < \theta_{\max} = \frac{\theta}{1-w_0}
\end{align}
with the values of \eqref{eq:thetamax}. In physical units this is the Courant condition $c(\bar u)\,\dt/\dx < \sqrt{\theta_{\max}}$ with the local wave speed.
\end{proposition}
\begin{proof}
By \eqref{eq:linearized_feq} the linearized equilibrium is
\begin{align*}
   \delta f^{\eq}_{\bm{i}} = w_{\bm{i}}(\bar u)\Big(\delta u + \frac{\bm{c}_{\bm{i}}\cdot\delta\bm{j}}{\theta(\bar u)}\Big),
\end{align*}
and the weights $\bm{w}(\bar u)$ satisfy \eqref{eq:weightconditions} with $\theta(\bar u)$. The moving weights in \eqref{eq:localweights} are positive because $\theta(\bar u)>0$, and $w_0(\bar u)>0$ is equivalent to \eqref{eq:cfl_nl}. Under this condition \cref{cor:stabd} applies to the linearized scheme.
\end{proof}

The proposition is a statement for frozen coefficients; it does not imply stability of the nonlinear scheme. Its content is that $\omega = 2$ remains admissible for the nonlinear scheme under the Courant condition $\dt<\sqrt{\theta_{\max}}\,\dx/\max c$, and that the statements on sharpness after \cref{cor:stabd} carry over with $F'_{\mathrm{lat}}(\bar u)$ in place of $\theta$. Experiment~4 in \cref{sec:exp4} compares \eqref{eq:cfl_nl} with stability limits measured for simple waves.

The Hermite-type equilibrium \eqref{eq:hermite} does not have this property. In a numerical evaluation on $D_2Q_9$ with the standard weights, its linearization at $\omega = 2$ has a spectral radius above one at every sampled value $\theta(\bar u)\ne\theta$, with a growth of $2.0\,\%$ per step at $\theta(\bar u) = 0.30$ and of $5.0\,\%$ at $\theta(\bar u) = 0.43$. In this sense the projection property selects the equilibrium \eqref{eq:feq_quasilinear}.

\section{Relation to existing schemes and results}\label{sec:comparison}

The linear schemes of \cref{sec:derivation} are not new, and neither is the nonlinear equilibrium \eqref{eq:feq_quasilinear}. To our knowledge the following results are new: the necessity of two conserved moments in the sense of \cref{prop:orderintime}, the stability in the kinetic norm with the bounds $\theta_{\max}$ (\cref{thm:stability,cor:stabd}), the identity with the leap-frog scheme for arbitrary initial populations and the comparison of the time-step limits (\cref{prop:leapfrog}), the axis reduction with the order limit (\cref{prop:axis,cor:orderlimit}), and the linearized stability of the nonlinear scheme (\cref{prop:quasilinear_stability}). \Cref{tab:related} lists the prior works with their relation to the present schemes, and the paragraphs below give the details in order of decreasing closeness. We compare with these works on the level of schemes and statements; we did not run any scheme outside the family \eqref{eq:feqd}.

\begin{table}[tp]
\centering\footnotesize
\caption{Prior work on lattice Boltzmann schemes for the wave equation and on the tools used here, with the relation to the schemes \eqref{eq:feqd} and \eqref{eq:feq_quasilinear} of this paper. The last column names the statements of this paper that go beyond the cited work.}
\label{tab:related}
\begin{tabularx}{\textwidth}{@{}>{\raggedright\arraybackslash}p{2.55cm}>{\raggedright\arraybackslash}p{2.2cm}>{\raggedright\arraybackslash}p{2.75cm}LL@{}}
\toprule
prior work & lattice, collision & relation & available there & added here \\
\midrule
Chopard et al.\ \cite{chopard1997wave,chopard1998wave,chopard1998cellular} & $D_2Q_5$; $\omega = 2$ and $\omega<2$ & identical: $D_2Q_5$ member of \eqref{eq:feqd} & conserved sum of squares; condition on the rest weight & kinetic norm for all weights (\cref{cor:stabd}); sharpness (\cref{prop:leapfrog}); phase error (\cref{prop:phase}) \\
\addlinespace
Velasco et al.\ \cite{velasco2019lattice} & $D_2Q_5$, $D_3Q_7$ named; $\omega = 2$ & identical: \eqref{eq:feqd} written with the weights & comparison with a Hermite-type equilibrium & stability; projection property (\cref{prop:quasilinear_stability}) \\
\addlinespace
Dubois, Lallemand \cite{dubois2009towards,dubois2011quartic}; Augier et al.\ \cite{augier2013linear,augier2014rotational} & $D_1Q_3$ to $D_3Q_{27}$; several relaxation rates in $(0,2)$ & same schemes for general relaxation rates & equivalent equations to fourth order; isotropy conditions & stability and $\theta_{\max}$ (\cref{cor:stabd}); order limit (\cref{cor:orderlimit}) \\
\addlinespace
Dhuri et al.\ \cite{dhuri2017numerical} & $D_2Q_5$, $D_2Q_9$; $\omega = 2$ & identical & dispersion relations; projection of $D_2Q_5$ on $D_1Q_3$; Courant limit on $D_2Q_5$ & identity of schemes (\cref{prop:leapfrog}); reduction on all velocity sets (\cref{prop:axis}); $\theta_{\max}$ on $D_2Q_9$ and in 3D \\
\addlinespace
Bellotti et al.\ \cite{bellotti2022finite,bellotti2023truncation} & any lattice Boltzmann scheme & general theorem; \cref{prop:leapfrog}(i) is an explicit instance & finite-difference form for the conserved moments & explicit scheme and first step; comparison of limits (\cref{prop:leapfrog}) \\
\addlinespace
Kumar \cite{kumar2004isotropic}; Patra, Karttunen \cite{patra2006stencils}; Thampi et al.\ \cite{thampi2013isotropic} & finite-difference stencils & technique: conditions \eqref{eq:isofamilies} & isotropic Laplacians & nothing; their conditions are used as given \\
\addlinespace
Single-moment schemes \cite{yan2000lattice,zhang2009higher,lai2011lattice,DUAN201713,li2019mesoscopic,schlueter2018lattice} & one conserved moment & different schemes for the same equation & wave schemes with one conserved moment & position of the second datum (\cref{prop:orderintime}) \\
\addlinespace
Vectorial schemes \cite{bouchut1999construction,aregba2000discrete,graille2014approximation,kummerlaender2026automated} & one population set per unknown & different schemes for the system \eqref{eq:firstordersystem} & general conservation laws; automated OpenLB kernels \cite{kummerlaender2026automated} & nothing; these schemes are not analysed or compared here \\
\addlinespace
Simonis et al.\ \cite{simonis2020relaxation,simonis2023constructing}; Otomo et al.\ \cite{otomo2017two} & not tied to one lattice & other top-down constructions & relaxation systems; Taylor-expansion design & undetermined coefficients and relaxation rates (\cref{alg:recursion}) \\
\addlinespace
Dubois \cite{dubois2013stable}; Salmon \cite{salmon1999lattice}; Zhou \cite{zhou2002lattice,zhou2004lattice} & $D_1Q_3$; $D_2Q_9$ & nonlinear equilibrium: identical on $D_1Q_3$; shallow-water equilibrium without velocity-quadratic terms & bound $F'_{\mathrm{lat}}\le1$ on $D_1Q_3$ & linearization \eqref{eq:linearized_feq}; \cref{prop:quasilinear_stability} \\
\bottomrule
\end{tabularx}
\end{table}

\paragraph{Identical schemes.}
The linear scheme \eqref{eq:feqd} coincides with schemes from four groups of works. Chopard, Luthi and Wagen \cite{chopard1997wave} and Chopard, Luthi and Marconi \cite{chopard1998wave}, see also \cite[Ch.~7]{chopard1998cellular}, propose a lattice Boltzmann model for the wave equation on $D_2Q_5$. It has the conserved quantities $\Psi = \sum_i f_i$ and $\bm{J} = \sum_i\bm{v}_i f_i$, the equilibrium $a\Psi + \bm{v}_i\cdot\bm{J}/(2v^{2})$ for the moving velocities and $a_0\Psi$ for the rest velocity, and the relaxation parameter that corresponds to $\omega = 2$. In our notation this is the $D_2Q_5$ member of \eqref{eq:feqd} with $w_0 = a_0$, $w_{\mathrm a} = a$ and $\theta = 2a$. They also describe the dissipative case $\omega<2$ and a hexagonal seven-velocity variant without the anisotropy of the square lattice.

Velasco, Mu\~noz and Mendoza \cite{velasco2019lattice} develop a model for curvilinear coordinates. In the arXiv version of their article, the Cartesian model from which they start is attributed to Chopard and coworkers and is written with the weights of the velocity set: the moving populations have the equilibrium $(w_{\bm{i}}/c_s^{2})(c^{2}P + \bm{\xi}_{\bm{i}}\cdot\bm{J})$, and the rest population is fixed by the sum. This is \eqref{eq:feq_quasilinear} with a linear flux, that is \eqref{eq:feqd} with the rest weight shifted so as to set the wave speed. The authors state that the model runs on almost every velocity set and name $D_2Q_5$ and $D_3Q_7$; we did not find $D_2Q_9$, $D_3Q_{19}$ or $D_3Q_{27}$ treated there. The set $D_3Q_7$ is the case $w_{\mathrm d} = w_{\mathrm c} = 0$ of \cref{sec:schemed}.

Third, \eqref{eq:feqd} is the linear acoustic scheme studied by Dubois and Lallemand \cite{dubois2009towards,dubois2011quartic} and Augier et al.\ \cite{augier2013linear,augier2014rotational} on $D_1Q_3$, $D_2Q_9$, $D_2Q_{13}$, $D_3Q_{19}$ and $D_3Q_{27}$ with several relaxation rates.
Fourth, Dhuri et al.\ \cite{dhuri2017numerical} analyse the $D_2Q_5$ and $D_2Q_9$ schemes at $\omega = 2$.

\paragraph{What was available for these schemes.}
Chopard and coworkers state the conservation of $\sum_i f_i^{2}$ in their normalization, the stability condition $a_0\ge0$, and instabilities of a $D_2Q_9$ variant. The conserved quantity is the kinetic norm of \cref{cor:stabd}, which is $\sum_i f_i^{2}/w_i$ and reduces to a multiple of $\sum_i f_i^{2}$ for $a_0 = a$ or after a rescaling of the rest population. The condition $a_0>0$ is the bound $\theta<1/2$ of \cref{cor:stabd}. \Cref{prop:leapfrog} shows that this bound is sharp and that at $a_0 = 0$ the mode $(\pi,\pi)$ carries a Jordan block. We did not reconstruct their $D_2Q_9$ variant. An instability would be consistent with \cref{prop:nonexpansive} if the equilibrium of the variant lacks the projection property, as the Hermite-type equilibrium \eqref{eq:hermite} does.

Velasco et al.\ compare the equilibrium above with a Hermite-type equilibrium with respect to accuracy and use the latter as the basis of their curvilinear model. \Cref{sec:stabilitynl} adds a criterion that distinguishes the two when the wave speed varies: only the former keeps the projection property.

Dubois and Lallemand and Augier et al.\ derive the equivalent equations, in our terminology the modified equations, of the linear acoustic schemes to fourth order, with isotropy conditions on the equilibrium and on the relaxation rates. The modified equations of \cref{lem:wave1d,lem:waved} therefore overlap with these equivalent equations; we derived them independently with the recursion and do not claim them as new. These works state the condition $0<s_k<2$ on the relaxation rates, with the remark in \cite{augier2014rotational} that the value two can be used in particular cases. The equivalent equations of \cite{dubois2009towards} are polynomial in the parameters that correspond to our $\tau_{\bm{a}}$, and at the value zero they reproduce the $\eps$ and $\eps^{2}$ terms of \eqref{eq:modeq_wave}. We did not find the stability statements of \cref{sec:analysis} or the order limit in these works. The conditions \eqref{eq:isofamilies} are, moreover, the classical conditions for nine-, nineteen- and twenty-seven-point Laplacians with an isotropic leading error \cite{kumar2004isotropic,patra2006stencils}. That lattice Boltzmann weights generate such Laplacians, in the form of the operator $\mathcal L_{\bm{w}}$ of \eqref{eq:Lw}, is shown in \cite{thampi2013isotropic}.

Dhuri et al.\ work with the dispersion relations. They project $D_2Q_5$ onto $D_1Q_3$ along a lattice axis, obtain \eqref{eq:dispersion2}, identify the dispersion relation with that of the centred second-order finite-difference scheme, and conclude that $D_2Q_5$ is the most suitable lattice for linear acoustics. \Cref{prop:phase} agrees with this conclusion. Regarding stability, the arXiv version of their article defines the Courant number $C$ through the sound speed and relates it to the rest weight on $D_2Q_5$ by $C = \sqrt{(1-w_0)/2}$, with the largest value $1/\sqrt2$ at $w_0 = 0$. In our notation $C^{2} = \theta$, so this is the relation $1-w_0 = 2\theta$ of \cref{tab:thetamax} and the bound $\theta_{\max} = 1/2$. For $D_2Q_9$ they report that there is no such relation between $C$ and $w_0$, and we did not find a Courant limit for $D_2Q_9$ there. The values $\theta_{\max} = 3/5$ on the isotropic $D_2Q_9$ family and $9/19$ and $1/2$ in three dimensions are, to our knowledge, new. Beyond the dispersion relation, \cref{prop:leapfrog} adds the identity of the schemes for arbitrary initial populations, and \cref{prop:axis} extends the projection to every velocity set in $\{-1,0,1\}^{d}$, every raw-moment collision and arbitrary data.

\paragraph{Finite-difference equivalence.}
That a lattice Boltzmann scheme is a multi-step finite-difference scheme for its conserved moments is the theorem of Bellotti, Graille and Massot \cite{bellotti2022finite}, see also \cite{bellotti2023truncation}. Their Example~4 is the $D_1Q_3$ scheme with two conserved moments for a general relaxation rate, and they note that the $D_1Q_2$ scheme with one conserved moment becomes a leap-frog scheme at the relaxation rate two. \Cref{prop:leapfrog}(i) is the finite-difference formulation of \cite{bellotti2022finite} for the wave scheme at $\omega = 2$ in explicit form, including the first step. What it adds is the observation that the scheme for $u$ alone closes on $D_1Q_3$ and $D_2Q_5$, where it is the leap-frog scheme, and parts (ii) and (iii), which show where this identification ends and how the time-step limits differ. The equivalence of the transmission-line-matrix method with finite differences, an early instance of the same phenomenon, goes back to Johns \cite{johns1987relationship}.

\paragraph{Schemes that are not members of the family.}
Two groups of lattice Boltzmann schemes for the wave equation are different schemes. The first group conserves a single kinetic moment: Yan \cite{yan2000lattice}, Zhang, Yan and Dong \cite{zhang2009higher}, Lai and Ma \cite{lai2011lattice}, Duan, Kong and Guo \cite{DUAN201713} and Li, Lai and Shi \cite{li2019mesoscopic}. In \cite{DUAN201713,li2019mesoscopic} the conserved moment is $\partial_t u$, and $u$ is recovered by a time integration outside the kinetic step. In \cite{zhang2009higher} the wave equation is reached through conditions on higher moments in a multi-scale expansion. Schl\"uter, Kuhn and M\"uller \cite{schlueter2018lattice} apply the model of \cite{yan2000lattice} to antiplane shear, which is governed by the scalar wave equation. \Cref{prop:orderintime} explains a common feature of these schemes. As long as the relaxation rates of the non-conserved moments lie in $(0,2)$, the slow branches of the kinetic step carry one datum, so the second datum is carried outside the kinetic step or by constraints beyond the one-step slow dynamics. The proposition does not exclude such schemes, and \cref{rem:staggered} gives an example with one conserved moment that approximates the wave equation at $\omega = 2$.

The second group are the vectorial schemes \cite{bouchut1999construction,aregba2000discrete,graille2014approximation}, which give every conserved component its own set of populations and apply to any system of conservation laws, in particular to \eqref{eq:firstordersystem}. As stated above, we compare with neither group numerically.

\paragraph{Construction methods and code generation.}
The recursion of \cref{sec:construction} is one of several top-down constructions. In the relaxation-system construction of \cite{simonis2020relaxation,simonis2023constructing} the artificial variables correspond to the non-conserved moments of the present recursion and their relaxation rates to the $\omega_{\bm{a}}$. That construction was carried out for advection--diffusion equations; we did not attempt to derive the wave schemes from a relaxation system. Otomo, Boghosian and Dubois \cite{otomo2017two} design equilibria from the target equation by Taylor expansion. The difference of the present procedure from both is that the equilibrium coefficients and the relaxation rates are unknowns of a solvability test, and that the conserved moments are justified by \cref{prop:orderintime}.

Kummerl\"ander, Bukreev and Krause \cite{kummerlaender2026automated} automate the vectorial route and emit OpenLB kernels for a range of systems. Their examples include the Maxwell system in two dimensions, which reduces to the scalar wave equation and is discretized there with three population sets. This is the work closest to the generator of \cref{sec:pipeline}. The two approaches differ in the kinetic structure, one population set per unknown there and a single set with the conserved moments $u$ and $\bm{j}$ here. Code generation from a given collision model is established in lbmpy \cite{bauer2021lbmpy} and in OpenLB \cite{openlb2025release}. Specific to our generator are the solvability test with undetermined equilibrium coefficients and the modified equations, which it returns for any scheme with a raw-moment collision.

\paragraph{Nonlinear equilibrium.}
The equilibrium \eqref{eq:feq_quasilinear} is that of Dubois \cite{dubois2013stable} on $D_1Q_3$, including the bound $F'_{\mathrm{lat}}\le1$, and on $D_2Q_9$ it is the shallow-water equilibrium of Salmon \cite{salmon1999lattice} and Zhou \cite{zhou2002lattice,zhou2004lattice} without the terms quadratic in the velocity (\cref{sec:nonlinear_scheme}). We add the observation that its linearization is a member of the linear family with the local weights \eqref{eq:localweights}, and from it the linearized stability under the local Courant condition (\cref{prop:quasilinear_stability}).

Further lattice Boltzmann schemes for wave propagation exist for elastic solids \cite{obrien2012lattice,murthy2018lattice,escande2020lattice,boolakee2025elastodynamics} and for electrodynamics \cite{mendoza2010three}. They are outside the scalar setting of this paper.

\section{Generator and emission of code for OpenLB}\label{sec:pipeline}

The derivations of \cref{sec:construction,sec:derivation} are implemented in a symbolic generator, which also emits the schemes as code for the library OpenLB. This section describes what the generator is given, what it computes and how the emitted code is tied to the derived scheme. The numerical experiments made with the emitted code follow in \cref{sec:verification}.

\subsection{The generator}\label{sec:generator}
The Python package \texttt{tdlbm} implements \cref{alg:recursion} with the computer algebra system SymPy for any space dimension and velocity set in $\{-1,0,1\}^{d}$. For linear target equations it works on Fourier symbols, and for nonlinear equilibria on the jet space.

The user provides the target equation with its structure from \cref{tab:structure}, that is the conserved moments and the scaling, the velocity set, and the assumption that the equilibrium is a local function $f^{\eq}_{\bm{i}}(u,\bm{j})$ of the conserved moments with one relaxation rate. The functional form of the equilibrium is not prescribed.

From this input the generator computes the equilibrium populations of the emitted code in the five steps that are numbered in \cref{fig:overview}. Step~1 is the comparison with the target equation and yields the second equilibrium moments and $\omega = 2$. Steps~2 to~4 solve the imposed requirements of \cref{sec:summary} symbolically, namely linearity, symmetry and the projection property, then the isotropy of the leading error, then the positivity of the weights. Step~5 selects the member on $D_3Q_{27}$. Each step sets up a system of equations, solves it, and records the equations, the solution and the unknowns that remain free. In addition, the generator performs the solvability test of \cref{sec:structure} with undetermined equilibrium coefficients, and it returns the modified equations of any given scheme with a raw-moment collision to a requested order; \cref{lem:wave1d,lem:waved,lem:quasilinear} were obtained in this way. Stability is not derived by the generator. It evaluates the von Neumann spectral radius of a given scheme numerically, which is the scan used in \cref{sec:stabilityd}.

Two measures tie the emitted code to the derived scheme. First, the code emitter takes the equilibrium from the result of the derivation and from no other source; a self-test replaces the result of step~1 and checks that the emitted code changes accordingly. Second, a self-test confirms that the generated case files in the supplementary package are the output of the emitter, and that the compiled collision kernels equal a plain BGK step of the derived scheme. Independently of the generator, every case was also implemented in NumPy; for the linear schemes only the dimension and the table of weights change in that implementation. \Cref{sec:setup} reports the agreement of the two realizations.

\subsection{Emission for OpenLB}\label{sec:openlb}
In OpenLB 1.9 \cite{krause2021openlb,openlb2025release} a collision model, called a dynamics, is a tuple of momenta, equilibrium, collision and a combination rule. The conserved moments $u$ and $\bm{j}$ are the bulk momenta of the library, and the relaxation is its BGK collision. The generator emits the equilibrium populations, after common subexpression elimination, as an equilibrium element in the velocity order of the descriptors \texttt{D2Q5}, \texttt{D2Q9}, \texttt{D3Q19} and \texttt{D3Q27}. It also emits a case, that is a complete program that initializes the populations by \eqref{eq:init} and evaluates the $\ell^{2}$ error against an exact solution. The equilibrium element is written for the CPU and GPU platforms of the library alike.

Every case can be compiled in two variants, which we compare in \cref{sec:exp5}. In the first, the dynamics tuple is compiled as it is; we call this the plain tuple. In the second, the code generation of OpenLB produces from the tuple a collision kernel in which the loop over the populations is unrolled and common subexpressions are eliminated; we call this the unrolled kernel, and the figures label it CSE. The two variants perform the same collision.

\section{Numerical experiments}\label{sec:verification}

The experiments of this section test the statements of \cref{sec:derivation,sec:analysis} with the generated OpenLB cases. Experiment~1 verifies the orders of convergence of \cref{cor:waved} and tests those of \cref{cor:quasilinear}, which is proved in one dimension, for the nonlinear scheme on $D_2Q_9$. Experiment~2 measures the stability limits and compares them with \cref{cor:stabd}. Experiment~3 tests the anisotropy and the growth of the phase error predicted by \cref{prop:phase}. Experiment~4 concerns the nonlinear scheme and \cref{prop:quasilinear_stability}, and Experiment~5 reports the throughput of the two kernel variants.

\subsection{Setup}\label{sec:setup}
All runs reported in this section were made with the generated cases on the GPU platform of OpenLB, at commit \texttt{4b911c38} of its public repository, in double precision on two NVIDIA RTX A5000 cards with $24$\,GB of memory each. The domain is the periodic box $(0,2)^{d}$ with $N$ cells per direction, and the wave speed is $c = 1$. Unless stated otherwise the weights are the standard weights, so that $\theta = 1/3$ and $\dt = \dx/\sqrt3$. The five cases are the linear scheme \eqref{eq:feqd} on $D_2Q_5$, $D_2Q_9$, $D_3Q_{19}$ and $D_3Q_{27}$ and the nonlinear scheme \eqref{eq:feq_quasilinear} on $D_2Q_9$.

The linear test problems are a travelling and a standing wave,
\begin{align}\label{eq:tests}
   &\text{travelling wave:} & u(\bm{x},t) &= \sin\big(\bm{k}\cdot\bm{x} + c|\bm{k}|t\big), & \bm{j} &= -c\,\frac{\bm{k}}{|\bm{k}|}\,u, \nonumber\\
   &\text{standing wave:} & u(\bm{x},t) &= \cos\big(c|\bm{k}|t\big)\prod_{\gamma=1}^{d}\sin(\pi x_\gamma), & \bm{j}(\cdot,0) &= \bm{0} .
\end{align}
The travelling wave has $\bm{k} = \pi(1,\dots,1)$ (diagonal wave) or $\bm{k} = \pi\bm{e}_1$ (axis wave); in the long-time runs $\bm{k}$ is multiplied by a mode number. The nonlinear test problem has the flux $F(u) = u + u^{2}/2$, hence $c(u) = \sqrt{1+u}$, and the simple wave
\begin{align}\label{eq:simplewave}
   u(\bm{x},t) = u_0(\xi), \qquad x_1 = \xi + c\big(u_0(\xi)\big)\,t, \qquad u_0(\xi) = A\sin(\pi\xi), \qquad j_1 = \int_0^{u}c(v)\,\dd v ,
\end{align}
along the first axis or, analogously, along the diagonal. It is smooth up to its breaking time $t_{\mathrm b}$, which is about $2.10$ for the amplitude $A = 0.3$. The populations are initialized by \eqref{eq:init} with the exact $u$ and $\bm{j}$ at $t = 0$.

We measure the error of $u$ in the discrete $\ell^{2}$ norm of \cref{sec:stabframework} and the experimental order of convergence between two consecutive grids $N_1<N_2$,
\begin{align}\label{eq:eoc}
   e_N \coloneqq \big\|u_N(\cdot,T) - u(\cdot,T)\big\|_{\ell^{2}}, \qquad \mathrm{EOC} \coloneqq \frac{\log\big(e_{N_1}/e_{N_2}\big)}{\log\big(N_2/N_1\big)} .
\end{align}
The final time of the convergence runs is $T = \sqrt3/4$, which is reached after $3N/8$ steps. \Cref{tab:setup} lists the parameters of the experiments. The finest grids were set by the memory of the devices.

\begin{table}[tbp]
\centering\small
\caption{Parameters of the experiments. All runs use $c = 1$ on $(0,2)^{d}$ and, unless a range of $\theta$ is given, the standard weights with $\theta = 1/3$.}
\label{tab:setup}
\begin{tabularx}{\textwidth}{@{}l>{\raggedright\arraybackslash}p{2.7cm}>{\raggedright\arraybackslash}p{2.6cm}LL@{}}
\toprule
experiment & cases & $\omega$ & grids & duration \\
\midrule
1 (order) & all five & $2$, $1.9$, $1.5$, $1.2$ & $N = 16$ to $14848$ ($D_2Q_9$), $16384$ ($D_2Q_5$); $N = 8$ to $488$ ($D_3Q_{19}$), $440$ ($D_3Q_{27}$) & $T = \sqrt3/4$ \\
\addlinespace
2 (stability) & four linear cases & $2$, $1.9$, $1.75$, $1.5$, $1.25$, $1$, $0.75$ & $2048^{2}$, $256^{3}$; bisection in $\theta$ & about $6\cdot10^{4}$ steps (2D), $4\cdot10^{3}$ steps (3D) \\
\addlinespace
3 (phase error) & $D_2Q_5$, $D_2Q_9$; long-time runs on all four linear cases & $2$ & $N = 16$ to $8192$; long-time runs from $1024^{2}$ and $256^{3}$ to the finest grids & $T = \sqrt3/4$; long-time runs up to $61061$ periods \\
\addlinespace
4 (nonlinear) & $D_2Q_9$ with $F(u)$ & $2$, $1.5$ (diagonal wave); $2$, $1.9$, $1.5$, $1.2$ (axis wave); bisection at $2$ & $N = 16$ to $14848$; bisection in $\theta$ on $2048^{2}$ & $T = \sqrt3/4$; up to $0.8\,t_{\mathrm b}$ and $0.95\,t_{\mathrm b}$ \\
\addlinespace
5 (throughput) & all five, both kernels & $2$ & $512^{2}$ and $64^{3}$ to the finest grids & benchmark runs \\
\bottomrule
\end{tabularx}
\end{table}

\paragraph{Agreement of the implementations.} Before the experiments we compared the GPU runs with two references on the common grids up to $256^{2}$ and $64^{3}$: runs of the same cases on the CPU platform with OpenLB release 1.9.0, and the independent NumPy implementation of \cref{sec:generator}. The errors $e_N$ deviate from those of the CPU runs by at most $2.5\cdot10^{-9}$ relatively and from those of the NumPy implementation by at most $2.2\cdot10^{-9}$ in the linear cases and $3.0\cdot10^{-7}$ in the nonlinear case. The latter value occurs on the coarsest grid, $N = 16$, and we attribute it to a half-cell offset of the node positions between the two codes: in a separate run of the NumPy implementation with the node positions of OpenLB the deviation at $N = 16$ is $4.8\cdot10^{-13}$. The two kernel variants were compared on grids up to $1024^{2}$ and $128^{3}$, and their errors differ by at most $1.5\cdot10^{-7}$ relatively. This comparison checks the generator and the emitted code; it is not a test of the numerical method.

\subsection{Experiment 1: order of convergence}\label{sec:exp1}
\begin{figure}[tb]
\centering
\includegraphics{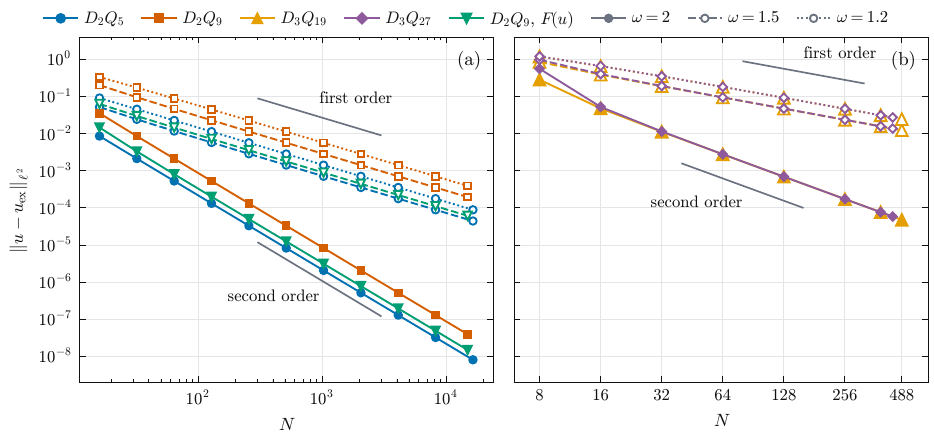}
\caption{Experiment~1: $\ell^{2}$ error $e_N$ of the diagonal travelling wave, and of the diagonal simple wave for the nonlinear case $D_2Q_9$, $F(u)$, against the number $N$ of cells per direction at $\theta = 1/3$ and $T = \sqrt3/4$. (a)~Two-dimensional lattices up to $N = 16384$ ($D_2Q_5$) and $14848$ ($D_2Q_9$). (b)~Three-dimensional lattices up to $N = 488$ ($D_3Q_{19}$) and $440$ ($D_3Q_{27}$). Filled markers and solid lines: $\omega = 2$; hollow markers: $\omega = 1.5$ (dashed) and $\omega = 1.2$ (dotted). The grey segments have the slopes $-2$ and $-1$.}
\label{fig:convergence}
\end{figure}

The aim is to verify that the schemes converge with second order at $\omega = 2$ and with first order for $\omega<2$, as \cref{cor:waved} states for the linear schemes and \cref{cor:quasilinear} for the nonlinear scheme in one dimension. We ran $55$ refinement series, that is sequences of runs on successively refined grids with all other parameters fixed: the five cases with the test problems \eqref{eq:tests} and \eqref{eq:simplewave}, the relaxation rates of \cref{tab:setup}, both kernel variants of \cref{sec:openlb}, and at $\omega = 2$ also members of the weight families with $\theta$ between $0.2$ and $0.55$. \Cref{fig:convergence} shows the error of the diagonal wave, and \cref{tab:eoc} gives the values on the finest grids.

\begin{table}[tb]
\centering\small
\caption{Experiment~1: error $e_N$ of the diagonal wave on the finest grid and EOC \eqref{eq:eoc} between the two finest grids, for $\omega = 2$ and $\omega = 1.5$. The complete table of all refinement series is part of the supplementary package.}
\label{tab:eoc}
\begin{tabular}{lrcccc}
\toprule
 & & \multicolumn{2}{c}{$\omega = 2$} & \multicolumn{2}{c}{$\omega = 1.5$}\\
\cmidrule(lr){3-4}\cmidrule(lr){5-6}
case & $N$ & $e_N$ & EOC & $e_N$ & EOC \\
\midrule
$D_2Q_5$ & $16384$ & $8.109\cdot10^{-9}$ & $2.00$ & $4.456\cdot10^{-5}$ & $1.00$\\
$D_2Q_9$ & $14848$ & $3.951\cdot10^{-8}$ & $2.00$ & $1.967\cdot10^{-4}$ & $1.00$\\
$D_2Q_9$, $F(u)$ & $14848$ & $1.494\cdot10^{-8}$ & $2.00$ & $6.162\cdot10^{-5}$ & $1.00$\\
$D_3Q_{19}$ & $488$ & $4.772\cdot10^{-5}$ & $2.00$ & $1.244\cdot10^{-2}$ & $1.00$\\
$D_3Q_{27}$ & $440$ & $5.871\cdot10^{-5}$ & $2.00$ & $1.380\cdot10^{-2}$ & $1.00$\\
\bottomrule
\end{tabular}
\end{table}

All $55$ refinement series show the predicted order. Between the two finest grids the EOC lies between $2.00$ and $2.01$ in the $36$ series at $\omega = 2$ and between $0.97$ and $1.03$ in the $19$ series at $\omega<2$. Three further features of \cref{fig:convergence} follow from the analysis. The error of $D_2Q_5$ is four times smaller than that of $D_2Q_9$ for the diagonal wave at $\omega = 2$, in accordance with \cref{prop:phase}. The errors of the two three-dimensional lattices coincide to plotting accuracy from $N = 32$ on, because the leading error \eqref{eq:waved_consistency} of the isotropic families is the same. For $\omega<2$ the error at $\omega = 1.2$ is twice that at $\omega = 1.5$, which is the ratio of the two values of $\tau = 1/\omega - 1/2$ in the damping coefficient of \cref{cor:waved}. A limitation of this experiment is its short duration: the final time is less than one period of the wave, so the dispersive error at $\omega = 2$ has little time to accumulate. Experiment~3 complements it with long runs.

\subsection{Experiment 2: stability limits}\label{sec:exp2}
\begin{figure}[tb]
\centering
\includegraphics{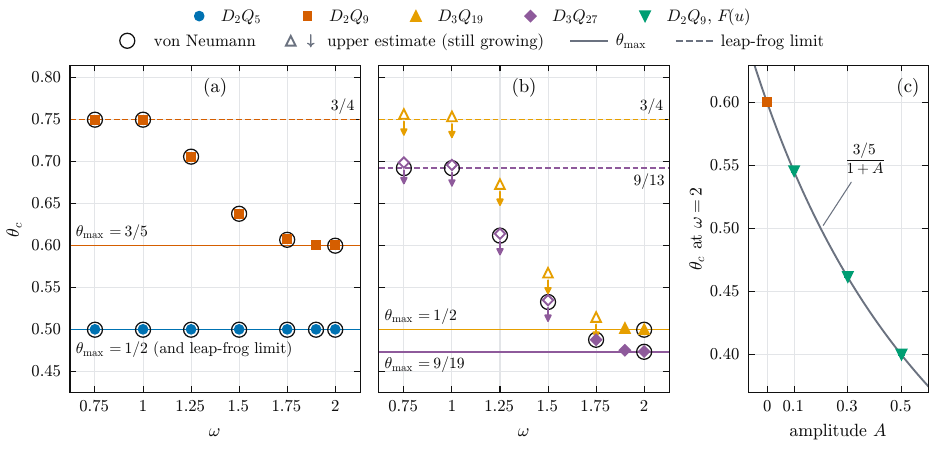}
\caption{Experiments~2 and~4: measured stability limit $\theta_c$ against the relaxation rate $\omega$ on (a)~$2048^{2}$ and (b)~$256^{3}$ cells; the brackets of the bisection are smaller than the markers. Rings: von Neumann scan. Solid lines: $\theta_{\max}$ of \cref{cor:stabd}; dashed lines: limits of the leap-frog scheme (\cref{tab:thetamax}). Hollow markers with an arrow are upper estimates: the last run counted as stable was still growing at its end. (c)~Nonlinear scheme at $\omega = 2$ against the amplitude $A$ of the simple wave, with the linear $D_2Q_9$ value at $A = 0$; the curve is $(3/5)/(1+A)$.}
\label{fig:stability}
\end{figure}

The aim is to test the sharpness of the bound $\theta_{\max}$ of \cref{cor:stabd} at $\omega = 2$ and to measure the stability limit for $\omega<2$. For every lattice and relaxation rate we determined the limit $\theta_c(\omega)$ by bisection in $\theta$ along the weight family. Each run starts from a plane wave to which a perturbation of amplitude $10^{-10}$ is added that excites all modes. Inspired from \cite{simonis2021linear}, a run counts as unstable if its error exceeds $1000$ or is not finite before the end of the run. The limit $\theta_c$ is the midpoint of the bracket between the largest stable and the smallest unstable value; the half-width of the brackets is at most $9\cdot10^{-4}$. \Cref{fig:stability}(a) and (b) and \cref{tab:boundary} show the result together with the values of the von Neumann scan of \cref{sec:stabilityd}.

\begin{table}[tb]
\centering\small
\caption{Experiment~2: measured stability limit $\theta_c(\omega)$ and, in parentheses, the value of the von Neumann scan where it was computed. Dagger: upper estimate, as in \cref{fig:stability}. Asterisk: the value of the scan lies outside the measured bracket. For $D_3Q_{19}$ at $\omega<2$ the scan was made at $\omega = 1.5$ and $1$ only; these two values are given in the text. The limits measured at $\omega = 1.9$ are shown in \cref{fig:stability} only; they exceed those at $\omega = 2$ by at most $0.0015$.}
\label{tab:boundary}
\begin{tabular}{lllll}\toprule
$\omega$ & $D_2Q_5$ & $D_2Q_9$ & $D_3Q_{19}$ & $D_3Q_{27}$\\\midrule
2 & 0.5004 (0.500) & 0.6005 (0.600) & 0.5004 (0.500) & 0.4741 (0.4737)\\
1.75 & 0.5004 & 0.6076 (0.607) & 0.5151$^{\dagger}$ & 0.4880 (0.488)\\
1.5 & 0.5004 & 0.6374 (0.638) & 0.5678$^{\dagger}$ & 0.5352$^{\dagger}$ (0.533)$^{\ast}$\\
1.25 & 0.5004 & 0.7060 (0.706) & 0.6733$^{\dagger}$ & 0.6143$^{\dagger}$ (0.612)$^{\ast}$\\
1 & 0.5004 & 0.7499 (0.750) & 0.7539$^{\dagger}$ & 0.6961$^{\dagger}$ (0.6923)$^{\ast}$\\
0.75 & 0.5004 & 0.7499 (0.750) & 0.7568$^{\dagger}$ & 0.6989$^{\dagger}$ (0.6923)$^{\ast}$\\
\bottomrule\end{tabular}

\end{table}

At $\omega = 2$ the measured brackets contain $\theta_{\max}$ on all four lattices, and a repetition on $4096^{2}$ and $384^{3}$ cells gave the same brackets. This is the numerical evidence for the sharpness of \cref{cor:stabd} on $D_2Q_9$, $D_3Q_{19}$ and $D_3Q_{27}$; on $D_2Q_5$ it confirms \cref{prop:leapfrog}. For $\omega<2$ the limit on $D_2Q_5$ remains $1/2$. On $D_2Q_9$ it rises to the leap-frog limit $3/4$ for $\omega\le1$, and measurement and scan agree within the brackets. Damping thus enlarges the stable range on the lattices with diagonal velocities, up to the limit of the leap-frog scheme with the same stencil.

The three-dimensional values for $\omega<2$ need a qualification. The runs detect an instability only if the error reaches the threshold within the run, and with about $4\cdot10^{3}$ steps they are fifteen times shorter than the two-dimensional ones. Slow growth therefore goes undetected, and the measured limits can only err upwards. In nine of the ten three-dimensional brackets at $\omega\le1.75$ the norm of $u$ in the last run counted as stable was growing again at the end of the run; these values are marked as upper estimates. The entries at $\omega\le1$ lie $0.004$ to $0.007$ above the leap-frog limits $3/4$ and $9/13$, and undetected slow growth is a possible reason for this. The runs do not settle the question, however. Two values of $\theta$ at which no growth is visible within the run remain above the leap-frog limits: $0.7531$ against $3/4$ on $D_3Q_{19}$ at $\omega = 0.75$, and $0.6941$ against $9/13$ on $D_3Q_{27}$ at $\omega = 1$. By our estimate from the recorded norms the runs do not resolve this difference, because a growth rate below about $0.011$ per step does not reach the threshold within $3.3\cdot10^{3}$ steps. The growth rates of the three runs nearest to each limit are linear in $\theta$ and vanish, by extrapolation, at $0.7500$ on $D_3Q_{19}$ and at $0.6923$ on $D_3Q_{27}$, for $\omega = 1$ and for $\omega = 0.75$. For the three-dimensional lattices at $\omega<2$ we therefore regard the values of the von Neumann scan as the result wherever the scan was made. On $D_3Q_{27}$ these are the values in \cref{tab:boundary}. On $D_3Q_{19}$ the scan gave $0.565$ at $\omega = 1.5$ and $3/4$ at $\omega = 1$ (\cref{sec:stabilityd}), which lie below the measured upper estimates $0.5678$ and $0.7539$; at the other relaxation rates below two only the upper estimates are available on this lattice.

\subsection{Experiment 3: anisotropy and long-time phase error}\label{sec:exp3}
The aim is to test \cref{prop:phase}: the dependence of the leading error on the direction, and the growth of the phase error \eqref{eq:phaselag} over many periods.

\begin{figure}[tb]
\centering
\begin{minipage}[c]{7.8cm}
\includegraphics{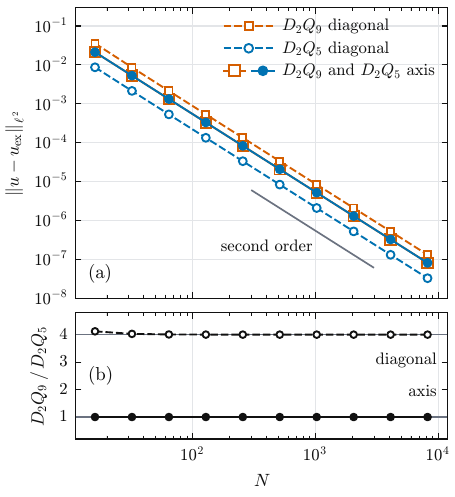}
\end{minipage}\hfill
\begin{minipage}[c]{7.6cm}
\caption{Experiment~3, direction of propagation ($\omega = 2$, $\theta = 1/3$, $T = \sqrt3/4$). (a)~$\ell^{2}$ error of $D_2Q_9$ and $D_2Q_5$ for the diagonal and the axis wave; the two axis curves coincide. (b)~Ratio of the $D_2Q_9$ error to the $D_2Q_5$ error. The predicted ratios are $4$ on the diagonal (\cref{prop:phase}) and $1$ on the axis (\cref{prop:axis}).}
\label{fig:direction}
\end{minipage}
\end{figure}

\paragraph{Direction.} \Cref{fig:direction} compares $D_2Q_5$ and $D_2Q_9$ at equal $\theta = 1/3$ for the diagonal and the axis wave. On the axis the two errors agree, with a ratio between $1.0000$ and $1.0001$ on all grids. This is statement (iii) of \cref{prop:axis}: the two schemes reduce to the same $D_1Q_3$ scheme. On the diagonal the ratio of the errors tends to the predicted value four; it is $4.12$ at $N = 16$ and $4.0002$ at $N = 8192$.

\begin{figure}[tb]
\centering
\includegraphics{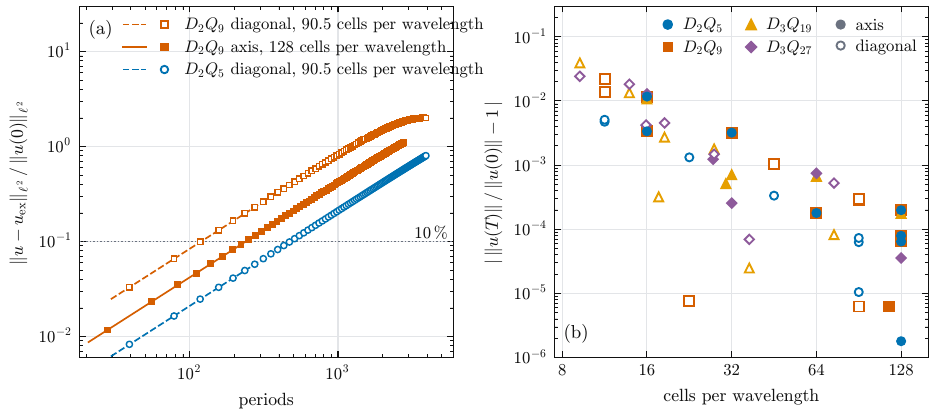}
\caption{Experiment~3, long-time runs at $\omega = 2$ and $\theta = 1/3$. (a)~Relative $\ell^{2}$ error against the number of periods on $1024^{2}$ cells for waves with $128$ (axis) and $90.5$ (diagonal) cells per wavelength. Markers: recorded history; lines: prediction \eqref{eq:phaselag}, without fitted parameters; dotted line: $10\,\%$. (b)~Deviation of $\|u(T)\|_{\ell^2}/\|u(0)\|_{\ell^2}$ from one at the end of the $54$ long-time runs against the number of cells per wavelength; filled markers: axis wave, hollow markers: diagonal wave.}
\label{fig:longtime}
\end{figure}

\paragraph{Long-time phase error.} \Cref{fig:longtime}(a) shows the relative error over several thousand periods for three runs on $1024^{2}$ cells. The lines are the prediction \eqref{eq:phaselag} with $A(\varphi)$ from \cref{prop:phase}; no parameter is fitted. The prediction reproduces the recorded histories: after $980$ periods of the diagonal wave on $D_2Q_9$, for example, the measured relative error is $0.802$ and the predicted one $0.801$. According to \eqref{eq:phaselag} the error reaches $10\,\%$ of the amplitude after $119$ periods for the diagonal wave on $D_2Q_9$, after $238$ periods for the axis wave on both lattices, and after $476$ periods for the diagonal wave on $D_2Q_5$. The recorded errors, which are sampled every $28$ to $39$ periods, first exceed $10\,\%$ at $157$, $249$ and $510$ periods. At $\omega = 2$ the error is therefore dominated by the phase error, which grows linearly in time at first and saturates at the size of the solution. The number of periods that can be computed to a given accuracy grows with the square of the number of cells per wavelength.

\paragraph{Amplitude.} \Cref{fig:longtime}(b) shows the ratio of the norm of $u$ at the end of the run to its initial value for all $54$ long-time runs at $\omega = 2$, which cover up to $61061$ periods. The ratio deviates from one by at most $3.9\cdot10^{-2}$, attained on $D_3Q_{19}$ with $9.2$ cells per wavelength, and by less than $10^{-3}$ for $64$ or more cells per wavelength. The panel does not test the conservation statement of \cref{cor:stabd}, however. The runs recorded $\|u\|_{\ell^{2}}$, whereas the quantity that is conserved at $\omega = 2$ is the kinetic norm $\|\bm{f}\|_{\bm{w},h}$, and $\|u\|_{\ell^{2}}$ alone is not conserved. The panel therefore shows only that the amplitude of $u$ does not drift. In the long-time runs that we made at $\omega = 1.9$ the solution decays, as the damping term of \cref{cor:waved} predicts. At the end of the two-dimensional runs the ratio is at most $1.5\cdot10^{-3}$. In the three-dimensional runs, which cover $168$ to $2400$ periods, it lies between $0.45$ at $128$ cells per wavelength and at most $3\cdot10^{-6}$ at $32$ or fewer; we do not evaluate these runs further here.

\subsection{Experiment 4: nonlinear flux}\label{sec:exp4}
The aim is to test whether the orders of \cref{cor:quasilinear}, which is stated for $D_1Q_3$, are also observed on $D_2Q_9$, and to test the stability condition \eqref{eq:cfl_nl} of \cref{prop:quasilinear_stability} for the simple wave \eqref{eq:simplewave}. The axis-parallel simple wave is constant in the transverse direction and thus tests the scheme only through its transverse sums, as in \cref{prop:axis}; we therefore also use the diagonal simple wave, for which this reduction is not available.

For the order of convergence, \cref{fig:convergence}(a) and \cref{tab:eoc} include the diagonal simple wave with $A = 0.3$. The EOC is $2.00$ at $\omega = 2$ and $1.00$ at $\omega = 1.5$, as predicted. For the stability limit, \cref{fig:stability}(c) shows the result of the bisection of Experiment~2 at $\omega = 2$ for the amplitudes $A = 0.1$, $0.3$ and $0.5$, with runs up to $80\,\%$ of the breaking time. The condition \eqref{eq:cfl_nl}, evaluated at the crest of the wave where $F'_{\mathrm{lat}} = \theta(1+A)$, predicts the limit $(3/5)/(1+A)$, that is $0.5455$, $0.4615$ and $0.4000$. The measured limits are $0.5459$, $0.4619$ and $0.4004$, and each bracket contains the predicted value. In these runs the frozen-coefficient condition at the state with the largest wave speed thus gives the stability limit of the nonlinear scheme.

The accuracy degrades as the wave approaches breaking. At $80\,\%$ of the breaking time on $4096^{2}$ cells the relative error at $\omega = 2$ lies between $3.4\cdot10^{-6}$ and $4.8\cdot10^{-5}$ for amplitudes from $0.05$ to $0.5$. It decreases with the amplitude, whereas the absolute error changes by a factor of $1.4$ only. At $95\,\%$ of the breaking time and $A = 0.3$ it is between $0.07$ and $0.12$ on $1024^{2}$ to $8192^{2}$ cells and does not decrease with $N$. There is no convergence near breaking, which is consistent with \cref{cor:quasilinear}, since the corollary assumes smooth solutions and the derivatives of the simple wave become unbounded at $t_{\mathrm b}$.

\subsection{Experiment 5: throughput and memory}\label{sec:exp5}
\begin{figure}[tb]
\centering
\includegraphics{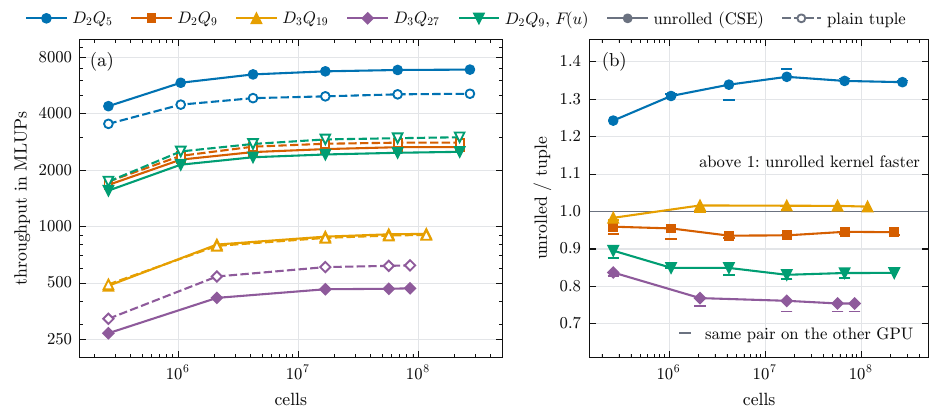}
\caption{Experiment~5: (a)~throughput in MLUPs against the number of cells for the unrolled kernel (solid lines, filled markers) and the plain tuple (dashed lines, hollow markers), best of the repeated runs, both variants on the same GPU. (b)~Ratio of the throughput of the unrolled kernel to that of the plain tuple; the short bars give the same ratio measured on the other GPU.}
\label{fig:throughput}
\end{figure}

The last experiment reports the cost of the schemes and compares the two kernel variants of \cref{sec:openlb}. We measure the throughput in million lattice updates per second (MLUPs) in benchmark runs without output and take the best of the repeated runs. \Cref{fig:throughput} shows the throughput against the number of cells, and \cref{tab:throughput} lists the values on the finest grids together with the memory per cell.

\begin{table}[tb]
\centering\small
\caption{Experiment~5: memory per cell and throughput on the finest grids for the unrolled kernel and the plain tuple, both measured on the same GPU.}
\label{tab:throughput}
\begin{tabular}{lrcccc}
\toprule
case & $N$ & bytes per cell & unrolled (MLUPs) & tuple (MLUPs) & ratio \\
\midrule
$D_2Q_5$ & $16384$ & $63$ & $6889$ & $5120$ & $1.35$\\
$D_2Q_9$ & $14848$ & $96$ & $2655$ & $2810$ & $0.94$\\
$D_2Q_9$, $F(u)$ & $14848$ & $96$ & $2508$ & $2999$ & $0.84$\\
$D_3Q_{19}$ & $488$ & $178$ & $915$ & $903$ & $1.01$\\
$D_3Q_{27}$ & $440$ & $244$ & $469$ & $621$ & $0.75$\\
\bottomrule
\end{tabular}
\end{table}

The throughput saturates above about $10^{7}$ cells. Over the range of grids the unrolled kernel is faster than the plain tuple only on $D_2Q_5$, by a factor of $1.24$ to $1.38$; here and in the following the ranges cover both devices. It is equally fast on $D_3Q_{19}$, with ratios from $0.98$ to $1.02$, and slower on $D_2Q_9$ ($0.93$ to $0.96$), in the nonlinear case ($0.82$ to $0.90$) and on $D_3Q_{27}$ ($0.73$ to $0.84$). On a given grid the ratios differ by up to $0.04$ between the two devices. For the present schemes the unrolled kernel is thus not an optimization in general. We did not examine why its throughput is lower on the larger velocity sets. One possible reason, which we state as a hypothesis only, is that the shipped kernels stem from the code generation of release 1.9.0. Among the two-dimensional schemes, $D_2Q_5$ needs about two thirds of the memory of $D_2Q_9$ and reaches more than twice its throughput. Together with its smaller phase error (Experiment~3) this makes $D_2Q_5$ the more economical lattice whenever an isotropic error is not required.

\section{Conclusion and outlook}\label{sec:conclusion}

We asked what a target equation of second order fixes in a lattice Boltzmann scheme, and what remains to be imposed or chosen. For the wave equation, two initial data that are both carried by slow branches require two conserved moments (\cref{prop:orderintime}). With $u$ and its flux conserved, the equation fixes the acoustic scaling, the second equilibrium moments $\theta u$ and, for second-order accuracy, the relaxation rate $\omega = 2$ (\cref{lem:wave1d,cor:wave1d}). On $D_1Q_3$ and $D_2Q_5$ this determines the scheme. On the larger velocity sets the higher equilibrium moments are fixed only after we impose linearity, symmetry, the projection property, an isotropic leading error and positive weights, and on $D_3Q_{27}$ one weight remains a choice (\cref{fig:overview}). The result is the known family of linear acoustic schemes.

For this family we have proved that the kinetic norm does not increase for relaxation rates in $(0,2]$ and is conserved at $\omega = 2$, and the positivity of the rest weight bounds $\theta$ by $3/5$, $9/19$ and $1/2$ on the isotropic families (\cref{thm:stability,cor:stabd}). At $\omega = 2$ the scheme on $D_1Q_3$ and $D_2Q_5$ is the leap-frog scheme for $u$, and on the lattices with diagonal velocities it agrees with the leap-frog scheme to second order (\cref{prop:leapfrog}). Along a lattice axis every scheme of the class reduces to the $D_1Q_3$ scheme, so that no member with positive weights exceeds second order (\cref{prop:axis,cor:orderlimit}). For a nonlinear flux the linearization of the shallow-water-type equilibrium remains in the stable family (\cref{prop:quasilinear_stability}). The experiments confirmed the orders of convergence, the sharpness of the bounds at $\omega = 2$ and the predicted growth of the phase error.

In practical terms, the lattice Boltzmann scheme at $\omega = 2$ is a leap-frog scheme in kinetic form, with the same time-step limit on $D_2Q_5$ and a stricter one on the lattices with diagonal velocities. Among the two-dimensional lattices $D_2Q_5$ has the smaller phase error, the smaller memory and the higher throughput, whereas the isotropic $D_2Q_9$ family offers an error that is independent of the direction. The kinetic form does not offer a higher order. It offers a local collision that runs efficiently on GPUs, a damping that is controlled by $\omega<2$ and enlarges the stable range up to the leap-frog limit, and the extension to a nonlinear flux by a change of the equilibrium alone.

All statements hold on periodic boxes, because the stability proof uses that streaming is an isometry and the order statements use Fourier modes. The stability of the nonlinear scheme is proved for its linearization about constant states only, and its $D_2Q_9$ case was tested on plane simple waves only. Variable coefficients, sources and damping terms are not covered, mixed equations and systems are not treated, and the emitted code uses the BGK collision only. The sharpness of $\theta_{\max}$ is proved on $D_1Q_3$ and $D_2Q_5$ and observed numerically on the other lattices, and for $\omega<2$ the limits measured in three dimensions are upper estimates, since the runs are short. The parabolic and elliptic cases served only as a check of the procedure. Three problems remain open. The first is the derivation of boundary conditions. At $\omega = 2$ the collision provides no damping, so a boundary rule must itself be non-expansive in the kinetic norm. The second is a scheme beyond second order. \Cref{prop:axis} leaves three routes: members with $\theta = 1$ and vanishing or signed weights in $d\ge2$, for which the kinetic norm is not available; collisions that relax combinations of raw moments with separate relaxation rates; and equilibria with derivative terms, for which we observed fourth-order accuracy but a weak instability at $\omega = 2$ in two dimensions (\cref{rem:nonlocal}). The third is the application of the construction to a target equation for which no scheme is known in advance, such as a system or an elliptic equation as a steady state in pseudo-time. The obstacle is that the conserved moments and the scaling of \cref{tab:structure} are at present an input of the recursion and would have to become one of its results.

\section*{Funding}
S.\ Simonis is supported by the PRIME programme of the German Academic Exchange Service (DAAD), funded by the Federal Ministry of Research, Technology and Space (BMFTR).

\section*{Acknowledgements}
We thank the OpenLB community for the release 1.9 and its code generation framework, on which the generator builds.

\section*{Author contributions}
\textbf{S.\ Simonis}: Conceptualization, Methodology, Validation, Formal analysis, Investigation, Software, Writing -- Original Draft, Writing -- Review \& Editing, Visualization, Project administration.
\textbf{M.\ J.\ Krause}: Resources, Software, Writing -- Review \& Editing, Funding acquisition.

\section*{Data and code availability}

The generator \texttt{tdlbm} and the data of this manuscript are available upon request. 
An open-source publication of both is planned. 
OpenLB release 1.9.0 is available from \cite{openlb2025release}, and the later state used is commit \texttt{4b911c38b0f94b52eaed8639900aefa38910b687} of \texttt{gitlab.com/openlb/release}.

\section*{Declaration of generative AI and AI-assisted technologies}
During the preparation of this work the authors made extensive use of a generative AI system (Claude, Anthropic). The system was used (i) to write and revise parts of the software (the generator \texttt{tdlbm}, its tests, the OpenLB case files and the scripts that ran and evaluated the GPU campaign), (ii) to carry out and cross-check the symbolic derivations and to check the proofs, including independent re-derivations by separate AI agents that led to corrections of earlier versions of several statements, (iii) to search and compare the literature, (iv) to draft, restructure and edit parts of the text, and (v) to produce the figures and tables from the computed data. The numerical campaign itself was run by the authors on their own hardware. The authors conceptualized, drafted and directed this work, reviewed and edited the output extensively, and take full responsibility for the content of the publication.

{\printbibliography[resetnumbers]}
\end{document}